\documentclass[11pt,reqno]{amsart}
\usepackage[T1]{fontenc}
\usepackage{amsmath,amssymb,mathtools}
\usepackage{microtype}
\usepackage[hidelinks]{hyperref}
\newtheorem{theorem}{Theorem}
\newtheorem{lemma}{Lemma}
\newtheorem{proposition}{Proposition}

\newcommand{\Fop}{\mathcal F}
\theoremstyle{remark}
\newtheorem*{remark*}{Remark}
\newcommand{\N}{\mathbb N}
\newcommand{\R}{\mathbb R}
\newcommand{\C}{\mathbb C}
\newcommand{\K}{\mathbb K}
\newcommand{\A}{\mathcal A}
\newcommand{\Lop}{\mathcal L}
\newcommand{\APP}{\mathrm{APP}}
\newcommand{\ENT}{\mathrm{ENT}}
\newcommand{\norm}[1]{\lVert #1\rVert}
\newcommand{\rank}{\operatorname{rank}}
\title[Spectral traces and tracelessness]{Spectral traces and tracelessness on Banach space operator ideals}
\author[D. N\'u\~nez-Alarc\'on]{Daniel N\'u\~nez-Alarc\'on}
\address{Department of Mathematics, Universidad Nacional de Colombia, Bogot\'a, Colombia}
\email{dnuneza@unal.edu.co}
\author{Daniel Pellegrino}
\address{Departamento de Matem\'atica, Universidade Federal da Para\'iba, Jo\~ao Pessoa, PB, Brazil}
\email{daniel.pellegrino@academico.ufpb.br}
\author[D. M. Serrano-Rodr\'iguez]{Diana Marcela Serrano-Rodr\'iguez}
\address{Department of Mathematics, Universidad Nacional de Colombia, Bogot\'a, Colombia}
\email{diserranor@unal.edu.co}
\date{}
\begin{document}
\begin{abstract}
We prove that partial eigenvalue sums are additive up to a uniformly bounded error on every complex quasi-Banach ideal of compact operators whose eigenvalues, arranged in decreasing order of modulus, decay as $O(1/j)$. As applications, we obtain spectral formulas for traces on operator ideals and construct ideals admitting nonzero singular traces. We also prove that norm-closed operator ideals are traceless. These results settle Problems 7, 11, 15, 18, 23 and 25 posed by Pietsch in 2023.
\end{abstract}
\maketitle

\section{Introduction}
Let $\K\in\{\R,\C\}$, $\N=\{1,2,\ldots\}$ and $\N_0=\{0,1,\ldots\}$. For Banach spaces $X,Y$ over $\K$, write $\Lop(X,Y)$, $\Fop(X,Y)$ and $\mathcal K(X,Y)$ for the bounded linear, finite-rank and compact operators from $X$ to $Y$, respectively. An operator ideal $\A$ assigns to each such pair a linear space
\[
 \Fop(X,Y)\subseteq\A(X,Y)\subseteq\Lop(X,Y),
\]
with $BTC\in\A(E,G)$ whenever $T\in\A(X,Y)$, $C\in\Lop(E,X)$ and $B\in\Lop(Y,G)$. A trace on $\A$ is a family of linear forms $\tau_X:\A(X,X)\to\K$ satisfying
\begin{equation}\label{eq:trace}
 \tau_Y(TC)=\tau_X(CT)\qquad(T\in\A(X,Y),\ C\in\Lop(Y,X)).
\end{equation}
No continuity is assumed. A trace is singular if it vanishes on finite-rank operators. On an ideal of operators on a fixed Hilbert space $H$, a trace means a linear form $\tau$ satisfying $\tau(AB)=\tau(BA)$ for $A$ in the ideal and $B\in\Lop(H,H)$. On the space $\ell_\infty(\N_0)$ of bounded sequences indexed by $\N_0$, a linear form $\psi$ is shift-invariant if $\psi\circ S_+=\psi$, where $S_+:\ell_\infty(\N_0)\to\ell_\infty(\N_0)$ is given by $S_+(u_0,u_1,\ldots)=(0,u_0,u_1,\ldots)$. Pietsch developed the relation between traces and shift-invariant linear forms in \cite{Pietsch1981,Pietsch1990,Pietsch2012,Pietsch2017,Pietsch2017IV,Pietsch2018}; for the history see \cite{Pietsch2014History}.

For a compact operator $T:X\to X$ on a complex Banach space, let $(\lambda_j(T))_{j\ge1}$ be its nonzero eigenvalues, repeated according to algebraic multiplicity, ordered by decreasing modulus, and completed by zeros if there are only finitely many nonzero eigenvalues. At ties use lexicographic order of real and imaginary parts. For each positive integer $N$, set
\[
 s_N(T)=\sum_{j=1}^N\lambda_j(T).
\]
For a real Banach space $X$ we use the complexification $X_\C=X+iX$ with the norm
\begin{equation}\label{eq:complexification}
 \norm{x+iy}_{X_\C}=\sup_{\theta\in\R}\norm{x\cos\theta-y\sin\theta}_X.
\end{equation}
For $T\in\Lop(X,Y)$ over $\R$, its complexification is $T_\C:X_\C\to Y_\C$, given by $T_\C(x+iy)=Tx+iTy$. It satisfies $\norm{T_\C}=\norm T$. The space $\ell_2(\C)$ carries its usual Hilbert norm.

We use $\ell_p$ for the usual scalar sequence space ($0<p\le\infty$) over the field under consideration. For $k\in\N_0$, put $\Delta_k=\{2^k,\ldots,2^{k+1}-1\}$. A trace on an ideal of compact operators is spectral in the sense of \cite[Subsection~2.4]{Pietsch2023} if the diagonal $D_c:\ell_2\to\ell_2$ with diagonal entries $c_k=2^{-k}\sum_{j\in \Delta_k}\lambda_j(T)$ at indices in $\Delta_k$ belongs to the Hilbert space component for every endomorphism $T$ in the ideal, and $\tau_X(T)=\tau_{\ell_2}(D_c)$. Over $\R$ we use the real parts of the eigenvalues of the complexification.

The weak trace class $\mathcal L_{1,\infty}(H)$ on a Hilbert space $H$ consists of the compact operators whose singular values $\sigma_j(T)$ (the eigenvalues of $(T^*T)^{1/2}$, counted with multiplicity and completed by zeros) satisfy $\sup_{j\ge1}j\sigma_j(T)<\infty$. If $S,T\in\mathcal L_{1,\infty}(H)$ and $H$ is complex, then
\[
 s_N(S+T)-s_N(S)-s_N(T)=O(1)\qquad(N\to\infty);
\]
see \cite[Lemma~5.7.5]{LSZ2012} and \cite[Lemma~2.2]{Ponge2023}. This estimate is related to the theory of commutators in Hilbert space operator ideals \cite{DFWW2004,DykemaKalton1998,Kalton1998,SukochevZanin2014}. In particular, by Semenov, Sukochev, Usachev and Zanin \cite[Theorems~4.1 and~6.3]{SSUZ2015}, every trace $\tau$ on $\mathcal L_{1,\infty}(\ell_2)$ over $\C$ has the form
\[
 \tau(T)=\psi\left(\left(\sum_{j\in\Delta_k}\lambda_j(T)\right)_{k\ge0}\right),
\]
for a unique shift-invariant linear form $\psi$ on $\ell_\infty(\N_0)$, not necessarily continuous. Our $\psi$ absorbs the factor $1/\log 2$ in their normalization. For weak Lorentz ideals on Hilbert space defined by a positive continuous, eventually decreasing regularly varying function $g$ of index $-1$, Ponge and Tian \cite[Eq.~(3.6)]{PongeTianI} obtain an error $O(Ng(N))$. In particular, the error is $o(G(N))$, where $G(N)=\int_0^N g(t)\,dt$; see \cite[Proposition~3.4]{PongeTianI} and \cite[Lemma~2.2]{PongeTianII}.

We write $I_X$ for the identity on $X$. A quasi-Banach operator ideal $\mathcal I$ is endowed with complete quasi-norms $\norm\cdot_{\mathcal I}$ on its components, a uniform quasi-triangle constant, and satisfies $\norm{I_\K}_{\mathcal I}=1$ and $\norm{BTC}_{\mathcal I}\le\norm B\norm T_{\mathcal I}\norm C$ for $T\in\mathcal I(X,Y)$, $C\in\Lop(E,X)$ and $B\in\Lop(Y,G)$. A complex quasi-Banach ideal $\mathcal I$ of compact operators is of eigenvalue type $\ell_{1,\infty}$ if $\sup_{j\ge1}j|\lambda_j(T)|<\infty$ for every $T\in\mathcal I(X,X)$ and every complex Banach space $X$.

\begin{theorem}[Spectral additivity]\label{thm:spectraldefect}
Let $\mathcal I$ be a complex quasi-Banach ideal of compact operators of eigenvalue type $\ell_{1,\infty}$. There is a constant $C_{\mathcal I}>0$ such that for every complex Banach space $X$, every $S,T\in\mathcal I(X,X)$ and every positive integer $N$,
\begin{equation}\label{eq:spectraldefect}
 |s_N(S+T)-s_N(S)-s_N(T)|\le C_{\mathcal I}(\norm S_{\mathcal I}+\norm T_{\mathcal I}).
\end{equation}
\end{theorem}

White \cite[Theorem~2.2]{White1996} proved that the spectral sum is a trace on quasi-Banach operator ideals of eigenvalue type $\ell_1$. Theorem~\ref{thm:spectraldefect} is its weak-$\ell_1$ counterpart on arbitrary complex Banach spaces. We apply White's theorem to a product ideal to obtain an entire regularized determinant. A Fourier coefficient of its logarithmic modulus approximates the partial eigenvalue sums, and a stability estimate for the mean-value property gives \eqref{eq:spectraldefect}. Proposition~\ref{prop:sharpdefect} shows that the order of the error is optimal.

Theorem~\ref{thm:spectraldefect} applies to the weak Weyl ideal $\mathcal W_1$ and the weak entropy ideal $\mathcal E_1$, defined in Section~\ref{sec:prelim}. They coincide on Hilbert spaces but are incomparable on the class of all Banach spaces (Theorem~\ref{thm:entweyldifferent}). Problem~16 of \cite{Pietsch2023} was settled in \cite{Companion2026} by constructing nonzero bounded singular spectral traces on $\mathcal W_1$; the determinant argument there gives asymptotic additivity of $s_N/\log N$. The uniform estimate \eqref{eq:spectraldefect} gives spectrality of the traces in Problems~11 and~15 and the unique spectral extension to $\mathcal E_1$ of every trace on the weak trace class (Problem~18). Problem~3 of \cite{Pietsch2023}, on the spectrum of the backward shift on complex quasi-Banach shift-monotone sequence ideals, was settled in \cite{BackwardShift2026}.

An operator ideal is norm-closed if each of its components is closed in the operator norm.
\begin{theorem}[Problem 7]\label{thm:trace}
Every trace on a norm-closed operator ideal defined over the class of all Banach spaces is zero.
\end{theorem}

On the Argyros--Haydon space $G$ \cite{ArgyrosHaydon2011} (or its complexification over $\C$), Pietsch's singular trace takes the value one at $I_G$ \cite{Pietsch2013Strange,Pietsch2023}. We prove that it vanishes on weakly compact operators in its domain, in particular on its reflexive space components (Problem~23). It extends to the sum of its original ideal and the compact ideal and retains this vanishing property. The resulting ideal contains a noncompact identity, coincides with the compact ideal on Hilbert space, and differs from the ideals in Theorems~1.19, 2.26 and~2.27 of \cite{Pietsch2023} (Problem~25).

\section{Notation and preliminaries}\label{sec:prelim}
Unless otherwise stated, all spaces are over $\K$. We index the canonical vectors of $\ell_2$ by $\N$ and those of $\ell_\infty(\N_0)$ by $\N_0$. For quasi-normed spaces $E,F$, we also write $\Lop(E,F)$ for the bounded linear operators, with the operator quasi-norm. We use $\rank T$ for the dimension of the range of $T$ and $\bigoplus_{k}X_k$ with a subscript $c_0$ for the space of sequences $x_k\in X_k$ with $\norm{x_k}\to0$, endowed with the supremum norm.

For $u=(u_j)_{j\in\N_0}\in\ell_\infty(\N_0)$, put
\[
 o_k(u)=\sup_{j\ge k}|u_j|,\qquad k\in\N_0.
\]
A \emph{shift-monotone sequence ideal} is a nonzero proper linear subspace $Z$ of $\ell_\infty(\N_0)$ invariant under the forward shift $S_+$ and satisfying
\begin{equation}\label{eq:solid}
 v\in Z,\quad u\in\ell_\infty(\N_0),\quad o_k(u)\le o_k(v)\ (k\in\N_0)\quad\Longrightarrow\quad u\in Z.
\end{equation}
Let $e_j$ denote the canonical coordinate vector at index $j$ (in the sequence space under consideration). Write $f(\N_0)$ for the space of finitely supported sequences and $c_0(\N_0)$ for the space of null sequences. The quasi-norm of a quasi-normed shift-monotone sequence ideal $Z$ is required to satisfy
\begin{gather*}
 \norm{e_0}_Z=1,\qquad S_+|_Z\in\Lop(Z,Z),\\
 v\in Z,\quad u\in\ell_\infty(\N_0),\quad o_k(u)\le o_k(v)\ (k\in\N_0)
 \ \Longrightarrow\ \norm{u}_Z\le\norm{v}_Z.
\end{gather*}
If $Z$ is complete, it is called a quasi-Banach shift-monotone sequence ideal.

\begin{lemma}\label{lem:sequencefacts}
For every shift-monotone sequence ideal $Z$, one has $f(\N_0)\subseteq Z\subseteq c_0(\N_0)$. If $Z$ is quasi-normed, then $\norm{|u|}_Z=\norm u_Z$ and $\norm u_\infty\le\norm u_Z$ for $u\in Z$.
\end{lemma}
\begin{proof}
For nonzero $v\in Z$, \eqref{eq:solid} gives $o_0(v)e_0\in Z$; shift invariance gives $f(\N_0)\subseteq Z$. If $v\in Z\setminus c_0(\N_0)$, then $c=\inf_k o_k(v)>0$. Every bounded sequence $w$ with $\norm w_\infty\le c$ belongs to $Z$ by \eqref{eq:solid}, contrary to the properness of $Z$. The equalities $o_k(|u|)=o_k(u)$ give the first norm assertion. The inequalities $o_k(\norm u_\infty e_0)\le o_k(u)$ and the normalization give the second.
\end{proof}

By the Aoki--Rolewicz theorem \cite{Aoki1942,Rolewicz1957}, every quasi-norm is equivalent to a $p$-norm for some $0<p\le1$, that is, a quasi-norm $|\cdot|$ satisfying $|x+y|^p\le |x|^p+|y|^p$. In a complete space, $\sum_j |x_j|^p<\infty$ implies convergence of $\sum_j x_j$.

Write $E^*=\Lop(E,\K)$ for the continuous dual and $B_E$ for the closed unit ball of a Banach space $E$. For any quasi-Banach operator ideal $\A$ and $T\in\A(X,Y)$, we have $\norm T\le\norm T_\A$ by applying the ideal inequality and normalization to the scalar operators $\xi\mapsto\xi y^*(Tx)$, for $x\in B_X$ and $y^*\in B_{Y^*}$. For $T\in\Lop(X,Y)$ and $n\in\N$, the approximation numbers are
\[
 a_n(T)=\inf\{\norm{T-F}:F\in\Lop(X,Y),\ \rank F<n\}.
\]
If $\A$ is a quasi-Banach operator ideal, the corresponding generalized approximation numbers of $T\in\A(X,Y)$ are
\[
 a_n(T\mid\A)=\inf\{\norm{T-F}_{\A}:F\in\Lop(X,Y),\ \rank F<n\}.
\]
The approximation ideal $\A_Z^{\APP}$ is defined by
\begin{align*}
 \A_Z^{\APP}(X,Y)&=\{T\in\A(X,Y):(a_{2^k}(T\mid\A))_{k\in\N_0}\in Z\},\\
 \norm{T}_{\A_Z^{\APP}}&=\norm{(a_{2^k}(T\mid\A))_{k\in\N_0}}_Z.
\end{align*}
\begin{lemma}\label{lem:blockapprox}
Let $\A$ be a quasi-Banach operator ideal, $X,Y$ Banach spaces and $1\le q<\infty$. If $T=\sum_{h\ge0}T_h$ in $\A(X,Y)$, with $\rank T_h\le2^h$ and $\norm{T_h}_\A\le M2^{-h/q}$, then
\[
 a_{2^k}(T\mid\A)\le C_{\A,q}M2^{-k/q}\qquad(k\ge0).
\]
\end{lemma}
\begin{proof}
In an equivalent $p$-norm on $\A(X,Y)$, the rank of $\sum_{h<k}T_h$ is at most $2^k-1$. The geometric tail and equivalence of quasi-norms give
\[
 a_{2^k}(T\mid\A)\le\Big\|\sum_{h\ge k}T_h\Big\|_\A
 \le C_\A M\left(\sum_{h\ge k}2^{-hp/q}\right)^{1/p}
 =\frac{C_\A M2^{-k/q}}{(1-2^{-p/q})^{1/p}}.
\]
The equivalence constants can be chosen in terms of the uniform quasi-triangle constant of $\A$.
\end{proof}
When $\A=\Lop$, we write $\Lop_Z^{\APP}$. By \cite[Theorem~1.33]{Pietsch2023}, $\A_Z^{\APP}$ is a quasi-Banach operator ideal whenever $Z$ is a quasi-Banach shift-monotone sequence ideal. For a sequence ideal without a quasi-norm, the same membership definition applies to $\Lop_Z^{\APP}$.

\subsection{Weyl, summing and entropy ideals}
For $0<r<\infty$ and $0<t\le\infty$, write
\begin{align*}
 d_{r,t}&=\{u\in c_0(\N_0):(2^{k/r}o_k(u))_{k\in\N_0}\in\ell_t\},\\
 \norm{u}_{d_{r,t}}&=\norm{(2^{k/r}o_k(u))_{k\in\N_0}}_{\ell_t}.
\end{align*}
In Pietsch's notation, $\mathcal A_{r,t}^{\APP}=\mathcal A_{d_{r,t}}^{\APP}$.

For Banach spaces $X,Y$, $0<r<\infty$, $n\in\N$ and $T\in\Lop(X,Y)$, put
\begin{align*}
 x_n(T)&=\sup_{\substack{A\in\Lop(\ell_2,X)\\\norm A\le1}}a_n(TA),\\
 \norm T_{\mathcal W_r}&=\sup_{k\ge0}2^{k/r}x_{2^k}(T),\\
 \mathcal W_r(X,Y)&=\{T\in\Lop(X,Y):\norm T_{\mathcal W_r}<\infty\}.
\end{align*}
Thus $\mathcal W_r=\Lop_{r,\infty}^{\mathrm{WEYL}}$ is a quasi-Banach operator ideal; see \cite{Levitina2014,Pietsch2023}. Set $\mathcal W_\infty=\Lop$ and $\mathcal P_{\infty,2}=\Lop$. For $2\le r<\infty$, let $\mathcal P_{r,2}$ denote the ideal of absolutely $(r,2)$-summing operators. For $T\in\Lop(X,Y)$, set
\[
 \pi_{r,2}(T)=\sup\left\{\left(\sum_{j=1}^m\norm{TAe_j}^r\right)^{1/r}:
 m\in\N,\ A\in\Lop(\ell_2^m,X),\ \norm A\le1\right\}.
\]
Thus $\mathcal P_{r,2}(X,Y)=\{T\in\Lop(X,Y):\pi_{r,2}(T)<\infty\}$, and $\pi_{r,2}$ is its ideal norm.
For $1<r\le\infty$, let $r'$ be the conjugate index, with $\infty'=1$, and set
\[
 \mathcal J^{\mathrm W}_r=(\mathcal W_r)_{d_{r',\infty}}^{\APP},\qquad
 \mathcal J^{\mathrm P}_r=(\mathcal P_{r,2})_{d_{r',\infty}}^{\APP}\quad(r\ge2).
\]

For $T\in\Lop(X,Y)$ and $n\in\N$, define the dyadic entropy number
\[
 e_n(T)=\inf\left\{\varepsilon>0:T(B_X)\subseteq\bigcup_{j=1}^{2^{n-1}}(y_j+\varepsilon B_Y),\ y_j\in Y\right\}.
\]
For a shift-monotone sequence ideal $Z$, put
\[
 \Lop_Z^{\ENT}(X,Y)=\{T\in\Lop(X,Y):(e_{2^k}(T))_{k\in\N_0}\in Z\}.
\]
For $0<r<\infty$, put
\[
 \mathcal E_r(X,Y)=\{T\in\Lop(X,Y):\norm T_{\mathcal E_r}:=\sup_{n\ge1}n^{1/r} e_n(T)<\infty\}.
\]
By monotonicity, $\mathcal E_r=\Lop_{d_{r,\infty}}^{\ENT}$ with equivalent quasi-norms. We use the displayed quasi-norm; division by $\norm{I_\K}_{\mathcal E_r}$ gives the normalized ideal quasi-norm. Put $\mathcal E_\infty=\Lop$ with the operator norm and $1'=\infty$.

By monotonicity,
\[
 \norm T_{\mathcal W_r}\le\sup_n n^{1/r}x_n(T)\le2^{1/r}\norm T_{\mathcal W_r}.
\]

\section{Compactness in weak Weyl ideals}
\begin{proposition}\label{thm:weylcompact}
Let $X,Y$ be Banach spaces and $T\in\Lop(X,Y)$. If $T$ is not compact, then there exists $c_T>0$ such that
\begin{equation}\label{eq:noncompactweyl}
 x_n(T)\ge c_T n^{-1/2}\qquad(n\in\N).
\end{equation}
Consequently $\mathcal W_r(X,Y)$ consists of compact operators for every $0<r<2$. The exponent $1/2$ in \eqref{eq:noncompactweyl} is optimal: the formal inclusion $J:\ell_1\to\ell_2$ is not compact and $x_n(J)=n^{-1/2}$ for every $n\in\N$.
\end{proposition}
\begin{proof}
Since $T$ is not compact, choose $\delta>0$ and a sequence $(u_j)$ in $B_X$ such that
\[
 \norm{Tu_i-Tu_j}_Y\ge\delta\qquad(i\ne j).
\]
By Rosenthal's $\ell_1$ theorem (Dor's theorem in the complex case), $(Tu_j)$ has a subsequence which is either equivalent to the unit vector basis of $\ell_1$ or weakly Cauchy; see \cite{Dor1975,Rosenthal1974}. In the latter case, writing $(Tu_{j_i})$ for the subsequence, form the differences
\[
 T(u_{j_{2i}}-u_{j_{2i-1}}),\qquad i\ge1.
\]
The differences are weakly null and have norms between $\delta$ and $2\norm T$. They therefore have a basic subsequence by the Bessaga--Pe\l czy\'nski selection principle \cite{Diestel1984}. In either case there are vectors $(v_i)_{i\ge1}$ in $X$ with $\norm{v_i}\le2$ such that $(Tv_i)_{i\ge1}$ is a basic sequence in $Y$, with $\inf_i\norm{Tv_i}>0$.

By Hahn--Banach, there exist $f_i\in Y^*$ and $L>0$ such that
\[
 \sup_i\norm{f_i}\le L,\qquad f_i(Tv_j)=\begin{cases}1,&i=j,\\0,&i\ne j.\end{cases}
\]
For $m\in\N$ define the operators
\begin{align*}
 A_m:\ell_2^m\to X,\qquad A_m((t_i)_{i=1}^m)&=\frac{1}{2\sqrt m}\sum_{i=1}^m t_iv_i,\\
 B_m:Y\to\ell_\infty^m,\qquad B_my&=\frac1L(f_i(y))_{i=1}^m.
\end{align*}
For $t=(t_i)_{i=1}^m\in\ell_2^m$ and $y\in Y$,
\[
 \norm{A_mt}\le\frac{1}{2\sqrt m}\sum_{i=1}^m2|t_i|
 \le\norm{t}_2,\qquad
 \norm{B_my}_\infty\le\frac{1}{L}\max_{1\le i\le m}\norm{f_i}\norm y\le\norm y.
\] Writing $I_m:\ell_2^m\to\ell_\infty^m$ for the formal inclusion, we have $B_mTA_m=(2L\sqrt m)^{-1}I_m$. Extending $A_m$ by zero on the orthogonal complement of $\ell_2^m$ in $\ell_2$, the definition of Weyl numbers and the ideal property of approximation numbers imply
\begin{equation}\label{eq:compactreduction}
 x_n(T)\ge a_n(TA_m)\ge a_n(B_mTA_m)=\frac{a_n(I_m)}{2L\sqrt m}.
\end{equation}
If $F:\ell_2^m\to\ell_\infty^m$ has rank less than $n\le m$, its rows, identified with vectors in $\ell_2^m$, lie in a subspace $M$ of dimension at most $n-1$. Let $P_M$ denote the orthogonal projection onto $M$. Then
\[
 \begin{aligned}
 \norm{I_m-F}&\ge\max_{1\le i\le m}\norm{(I-P_M)e_i}_2\\
 &\ge\left(\frac1m\sum_{i=1}^m\norm{(I-P_M)e_i}_2^2\right)^{1/2}
 \ge\sqrt{1-\frac{n-1}{m}}.
 \end{aligned}
\]
Here $\sum_{i=1}^m\norm{(I-P_M)e_i}_2^2=m-\dim M$, by the trace of an orthogonal projection. Taking the infimum over $F$ and setting $m=2n$ in \eqref{eq:compactreduction}, we obtain
\[
 x_n(T)\ge\frac{1}{2L\sqrt{2n}}\sqrt{1-\frac{n-1}{2n}}\ge\frac{1}{4L\sqrt n}.
\] If $0<r<2$ and $T\in\mathcal W_r(X,Y)$, then $n^{1/2}x_n(T)\to0$, so $T$ is compact.

For the reverse example, let $A:\ell_2\to\ell_1$ be a contraction, and let $e_i^*\in\ell_\infty$ be the $i$th coordinate functional on $\ell_1$. For each $m\in\N$, integration over the uniform measure $\nu_m$ on $\{-1,1\}^m$ gives
\[
 \sum_{i=1}^m\norm{A^*e_i^*}_2^2
 =\int\left\|A^*\left(\sum_{i=1}^m\varepsilon_i e_i^*\right)\right\|_2^2\,d\nu_m(\varepsilon)\le1.
\]
Here the dual of $\ell_2$ is identified isometrically with a Hilbert space. Since $JA:\ell_2\to\ell_2$ has row vectors represented by $A^*e_i^*$, letting $m\to\infty$ shows that its Hilbert--Schmidt norm is at most one. It follows that $a_n(JA)\le n^{-1/2}$ and $x_n(J)\le n^{-1/2}$. Conversely, the map $A_n:\ell_2\to\ell_1$ defined by
\[
 A_n((t_i)_{i\ge1})=n^{-1/2}(t_1,\ldots,t_n,0,0,\ldots)
\]
has norm one, and $JA_n$ has exactly $n$ nonzero singular values, all equal to $n^{-1/2}$. Hence $x_n(J)\ge n^{-1/2}$. The sequence $(Je_i)_{i\ge1}$ has no norm-convergent subsequence, which proves that $J$ is not compact.
\end{proof}

\section{Proof of Theorem~\ref{thm:spectraldefect}}
For a complex Banach space $X$ and $B\in\mathcal W_1(X,X)$ the Weyl eigenvalue inequality \cite{PietschWeyl1980} (see also \cite[Theorem~3.6.2]{Pietsch1987}) gives
\begin{equation}\label{eq:spectralweak}
 |\lambda_j(B)|\le C_0\norm B_{\mathcal W_1}/j\qquad(j\in\N),
\end{equation}
where $C_0$ is absolute. The operators in $\mathcal W_1(X,X)$ are compact by Proposition~\ref{thm:weylcompact}. Thus $\mathcal W_1$ has eigenvalue type $\ell_{1,\infty}$. Changing the ordering at ties changes $s_N(B)$ by at most $2N|\lambda_N(B)|\le 2C_0\norm B_{\mathcal W_1}$.

For Banach spaces $X,Y,Z$, $S,T\in\Lop(X,Y)$, $A\in\Lop(Y,Z)$ and $B\in\Lop(X,Y)$, the entropy sum and product inequalities are \cite{Carl1981,CarlStephani1990}
\begin{align}
 e_{2n-1}(S+T)&\le e_n(S)+e_n(T),\label{eq:entropy-add}\\
 e_{2n-1}(AB)&\le e_n(A)e_n(B).\notag
\end{align}
For a compact operator $T\in\Lop(X,X)$ on a complex Banach space, Carl's eigenvalue inequality \cite{Carl1981,CarlStephani1990} gives
\begin{equation}\label{eq:entropy-eigen}
 |\lambda_n(T)|\le\sqrt{2}\,e_n(T).
\end{equation}
Carl's comparison inequality \cite{Carl1981,CarlStephani1990} takes the form
\begin{equation}\label{eq:carlcomparison}
 \max_{1\le j\le n}j^\beta e_j(T)\le C_\beta\max_{1\le j\le n}j^\beta a_j(T)
 \qquad(\beta>0,\ n\in\N,\ T\in\Lop(X,Y)),
\end{equation}
where $C_\beta$ depends only on $\beta$.
\begin{proposition}
For $0<r<\infty$, $\mathcal E_r$ consists of compact operators and, after the normalization in Section~\ref{sec:prelim}, is a quasi-Banach operator ideal.
\end{proposition}
\begin{proof}
The entropy numbers satisfy the ideal inequality
\[
 e_n(ATB)\le\norm A e_n(T)\norm B.
\] Every finite-rank operator has exponentially decreasing entropy numbers (by finite-dimensional ball coverings). By \eqref{eq:entropy-add},
\[
 \norm{S+T}_{\mathcal E_r}\le2^{1/r}(\norm S_{\mathcal E_r}+\norm T_{\mathcal E_r}).
\]
Also $e_1(T)=\norm T$ and
\[
 |e_n(S)-e_n(T)|\le\norm{S-T}.
\]
If $(T_j)$ is Cauchy in $\mathcal E_r(X,Y)$, it converges in operator norm to some $T\in\Lop(X,Y)$. For every $\varepsilon>0$ there is $j_0$ such that $n^{1/r} e_n(T_j-T_l)\le\varepsilon$ for $j,l\ge j_0$ and $n\ge1$. Letting $l\to\infty$ and taking the supremum over $n$ proves $\norm{T_j-T}_{\mathcal E_r}\le\varepsilon$ for $j\ge j_0$. Thus $\mathcal E_r(X,Y)$ is complete. Every member of $\mathcal E_r$ is compact, since its entropy numbers tend to zero.
\end{proof}

\subsection{Uniform eigenvalue bounds and the product ideal}
Fix a complex quasi-Banach ideal $\mathcal I$ of compact operators of eigenvalue type $\ell_{1,\infty}$. Let $Q_{\mathcal I}\ge1$ satisfy $\norm{S+T}_{\mathcal I}\le Q_{\mathcal I}(\norm S_{\mathcal I}+\norm T_{\mathcal I})$ on every component of $\mathcal I$.
\begin{lemma}\label{lem:eigenuniform}
There is a finite constant $L_{\mathcal I}\ge1$ such that for every complex Banach space $X$,
\begin{equation}\label{eq:eigenuniform}
 \sup_{j\ge1}j|\lambda_j(T)|\le L_{\mathcal I}\norm T_{\mathcal I}\qquad(T\in\mathcal I(X,X)).
\end{equation}
\end{lemma}
\begin{proof}
Otherwise, for each $k\ge1$ choose a complex Banach space $X_k$ and $T_k\in\mathcal I(X_k,X_k)$ with $\norm{T_k}_{\mathcal I}\le2^{-k}$ and $\sup_j j|\lambda_j(T_k)|>k$. Let $E=(\bigoplus_{k\ge1}X_k)_{c_0}$, with coordinate injections $J_k:X_k\to E$ and projections $P_k:E\to X_k$. By the ideal inequality and the Aoki--Rolewicz theorem, $D=\sum_{k\ge1}J_kT_kP_k$ converges in $\mathcal I(E,E)$. Each $T_k$ is a diagonal block of $D$. Its nonzero eigenvalues, with their algebraic multiplicities, occur among the eigenvalues of $D$, so $|\lambda_j(T_k)|\le|\lambda_j(D)|$ for every $j$. Hence $\sup_j j|\lambda_j(D)|>k$ for every $k$, a contradiction.
\end{proof}

For quasi-Banach operator ideals $\mathcal I,\mathcal J$, an operator $T:Z\to X$ belongs to $(\mathcal I\circ\mathcal J)(Z,X)$ if $T=AB$ for some Banach space $Y$, $A\in\mathcal I(Y,X)$ and $B\in\mathcal J(Z,Y)$. Its product quasi-norm is the infimum of $\norm A_{\mathcal I}\norm B_{\mathcal J}$ over these factorizations.
\begin{lemma}\label{lem:product}
The product ideal $\mathcal I\circ\mathcal I$ is a quasi-Banach ideal of eigenvalue type $\ell_1$. More precisely, if $A\in\mathcal I(Y,X)$, $B\in\mathcal I(X,Y)$, then
\[
 j^2|\lambda_j(AB)|\le L_{\mathcal I}^2Q_{\mathcal I}^2\norm A_{\mathcal I}\norm B_{\mathcal I}\qquad(j\ge1).
\]
\end{lemma}
\begin{proof}
For $t>0$, consider the compact operator $M_t:X\oplus_\infty Y\to X\oplus_\infty Y$ given by
\[
 M_t=\begin{pmatrix}0&tA\\t^{-1}B&0\end{pmatrix}.
\]
The ideal inequality gives $\norm{M_t}_{\mathcal I}\le Q_{\mathcal I}(t\norm A_{\mathcal I}+t^{-1}\norm B_{\mathcal I})$. For a nonzero eigenvalue, $B$ and $A$ intertwine the corresponding generalized eigenspaces of $AB$ and $BA$, respectively. Both restrictions are injective, since $AB$ and $BA$ are invertible on those finite-dimensional spaces. Thus the algebraic multiplicities coincide. Since $M_t^2=\operatorname{diag}(AB,BA)$, spectral mapping gives $|\lambda_{2j}(M_t)|^2=|\lambda_j(AB)|$. If both factors are nonzero, take $t=(\norm B_{\mathcal I}/\norm A_{\mathcal I})^{1/2}$. By \eqref{eq:eigenuniform},
\[
 j^2|\lambda_j(AB)|=j^2|\lambda_{2j}(M_t)|^2
 \le\tfrac14 L_{\mathcal I}^2\norm{M_t}_{\mathcal I}^2
 \le L_{\mathcal I}^2Q_{\mathcal I}^2\norm A_{\mathcal I}\norm B_{\mathcal I}.
\]
If either factor is zero, the inequality is trivial.\par Write $\mathcal J=\mathcal I\circ\mathcal I$. Its quasi-norm dominates the operator norm and the ideal inequality follows by composing the factors. Finite-rank operators belong to $\mathcal J$ by factoring through their finite-dimensional ranges. It is normalized on $I_\K$. For $T_1,T_2\in\mathcal J(Z,X)$, choose factorizations $T_i=A_iB_i$ through $Y_i$ with both factor quasi-norms at most $(\norm{T_i}_{\mathcal J}+\varepsilon)^{1/2}$. Using the coordinate maps of $Y_1\oplus_\infty Y_2$ to form the row and column operators gives
\[
 \norm{T_1+T_2}_{\mathcal J}\le Q_{\mathcal I}^2\big((\norm{T_1}_{\mathcal J}+\varepsilon)^{1/2}+(\norm{T_2}_{\mathcal J}+\varepsilon)^{1/2}\big)^2.
\]
Letting $\varepsilon\downarrow0$ gives the quasi-triangle constant $2Q_{\mathcal I}^2$.\par To prove completeness, it suffices to consider series $\sum_n T_n$ with $\norm{T_n}_{\mathcal J}\le 2^{-n}$. Factor $T_n=A_nB_n$ through $Y_n$ with $\norm{A_n}_{\mathcal I},\norm{B_n}_{\mathcal I}\le2^{(1-n)/2}$. On $Y=(\bigoplus_n Y_n)_{c_0}$, let $P_n:Y\to Y_n$ and $J_n:Y_n\to Y$ be the coordinate maps. The series $A=\sum_n A_nP_n$ and $B=\sum_n J_nB_n$ converge in their respective $\mathcal I$-components by the Aoki--Rolewicz theorem. Their product is $\sum_n T_n$ in operator norm. The difference from the first $m$ terms factors as $(\sum_{n>m}A_nP_n)(\sum_{n>m}J_nB_n)$, whose $\mathcal J$-quasi-norm tends to zero. A Cauchy sequence has a subsequence whose $n$th successive difference has quasi-norm at most $2^{-n}$; the preceding argument and the quasi-triangle inequality give convergence of the full sequence. Thus $\mathcal J$ is a quasi-Banach operator ideal. Taking the infimum over factorizations in the displayed eigenvalue bound and summing over $j$ gives the eigenvalue type assertion.
\end{proof}

\subsection{Regularized determinants and a mean-value estimate}
Fix a complex Banach space $X$ and $S,T\in\mathcal I(X,X)$ with $L_{\mathcal I}Q_{\mathcal I}(\norm S_{\mathcal I}+\norm T_{\mathcal I})\le1$. Define $B:\C^2\to\mathcal I(X,X)$ by $B(z)=z_1S+z_2T$ for $z=(z_1,z_2)$, and put $|z|=(|z_1|^2+|z_2|^2)^{1/2}$ and $M_R=\max(1,R)$ for $R>0$.

\begin{lemma}\label{lem:determinant}
Define $d:\C^2\times\C\to\C$ by
\[
 d(z,w)=\prod_{j=1}^\infty (1-w\lambda_j(B(z)))\exp(w\lambda_j(B(z))).
\]
Then $d$ is entire and
\begin{equation}\label{eq:ballweyl}
 |\lambda_j(B(z))|\le M_R/j\qquad(|z|\le R,\ j\ge1).
\end{equation}
\end{lemma}
\begin{proof}
By \eqref{eq:eigenuniform} and the normalization,
\[
 j|\lambda_j(B(z))|\le L_{\mathcal I}Q_{\mathcal I}(|z_1|\norm S_{\mathcal I}+|z_2|\norm T_{\mathcal I})\le |z|.
\]
For $|u|\le1/2$ the principal logarithm satisfies
\[
 \log(1-u)+u=-\sum_{m=2}^\infty\frac{u^m}{m},\qquad
 |\log(1-u)+u|\le\frac{|u|^2}{2(1-|u|)}\le |u|^2.
\]
For fixed $R,L>0$ and $|z|\le R$, $|w|\le L$, all factors with $j>2LM_R$ satisfy this estimate by \eqref{eq:ballweyl}. Their logarithms are absolutely and uniformly summable, since $\sum_j j^{-2}<\infty$. Hence $d(z,\cdot)$ is entire for each $z$.

By Lemma~\ref{lem:product}, $\mathcal J=\mathcal I\circ\mathcal I$ has eigenvalue type $\ell_1$. White's theorem \cite[Theorem~2.2]{White1996} therefore gives a linear spectral trace $\operatorname{tr}_1$ on $\mathcal J$. Every word of length $m\ge2$ in $S,T$ belongs to $\mathcal J$ by the ideal property. By spectral mapping, with algebraic multiplicities, the function
\[
 p_m(z)=\sum_{j\ge1}\lambda_j(B(z))^m=\operatorname{tr}_1(B(z)^m)
\]
is a polynomial in $z_1,z_2$.
For $|z|\le R$ and $|w|<1/M_R$,
\[
 d(z,w)=\exp\left(-\sum_{m=2}^\infty\frac{w^m p_m(z)}m\right),
 \qquad |p_m(z)|\le M_R^m\sum_{j\ge1}j^{-2}.
\]
The series is absolutely convergent, since
\[
 \sum_{m=2}^\infty\sum_{j=1}^\infty\frac{|w\lambda_j(B(z))|^m}{m}
 \le \left(\sum_{j=1}^\infty j^{-2}\right)\sum_{m=2}^\infty\frac{(|w|M_R)^m}{m}<\infty.
\]
The Taylor coefficient of $w^m$ is a polynomial in $p_2,\ldots,p_m$ for $m\ge2$.

For $|u|\le1/2$ the preceding logarithm estimate gives $|(1-u)e^u|\le e^{|u|^2}$. For $|u|>1/2$ we have $\log(1+|u|)+|u|\le2|u|\le4|u|^2$. Hence $|(1-u)e^u|\le\exp(4|u|^2)$ for all $u\in\C$, which gives $|d(z,w)|\le\exp(4|w|^2M_R^2\sum_{j\ge1}j^{-2})$. If $c_m(z)$ is the coefficient of $w^m$, Cauchy's estimate on $|w|=2L$ gives, for $|z|\le R$ and $|w|\le L$ with $L>0$,
\[
 |c_m(z)w^m|\le 2^{-m}\exp\left(16L^2M_R^2\sum_{j\ge1}j^{-2}\right).
\]
Hence $\sum_m c_m(z)w^m$ converges normally on $\C^2\times\C$ to $d$, as required.
\end{proof}

\begin{lemma}\label{lem:fourier}
For $N\in\N$ and $z\in\C^2$ define
\begin{align*}
 m_N(z)&=\frac1{2\pi}\int_0^{2\pi}\log|d(z,Ne^{i\theta})|\,d\theta,\\
 g_N(z)&=\frac1{\pi N}\int_0^{2\pi}e^{-i\theta}\log|d(z,Ne^{i\theta})|\,d\theta.
\end{align*}
For $R\ge1$ and $|z|\le R$, one has $0\le m_N(z)\le M_RN$ and $|g_N(z)-s_N(B(z))|\le A_R$, where $A_R=1+M_R+M_R\log M_R$. Moreover, if $|v|=1$, $t>0$ and $|z|+t\le R$, then
\[
\left|\frac1{2\pi}\int_0^{2\pi}g_N(z+te^{i\alpha}v)\,d\alpha-g_N(z)\right|\le2M_R.
\]
\end{lemma}
\begin{proof}
Since $d(z,0)=1$, the finitely many logarithmic singularities on $|w|=N$ are integrable. Jensen's formula and the first Fourier coefficient of the regularized factors give
\begin{align}
 m_N(z)&=\sum_{j\ge1}\log^+(N|\lambda_j(B(z))|),\label{eq:strongjensen}\\
 g_N(z)&=\sum_{|\lambda_j(B(z))|>1/N}
 \left(\lambda_j(B(z))-\frac{1}{N^2\overline{\lambda_j(B(z))}}\right).\label{eq:strongfourier}
\end{align}
Here $\log^+a=\max(0,\log a)$ for $a>0$, with $\log^+0=0$. The zeros of $d(z,\cdot)$ in $|w|<N$ are precisely $1/\lambda_j(B(z))$ with $|\lambda_j(B(z))|>1/N$, counted with multiplicity, and the constant term is $\log|d(z,0)|=0$. Zeros on the boundary contribute zero. The first Fourier coefficient of $\log|(1-ae^{i\theta})e^{ae^{i\theta}}|$ is $0$ for $|a|\le1$ and $(a-1/\bar a)/2$ for $|a|>1$. For $|a|<1$ one has
\[
 \log|(1-ae^{i\theta})e^{ae^{i\theta}}|
 =-\operatorname{Re}\sum_{m=2}^\infty\frac{a^m e^{im\theta}}m,
\]
whose first Fourier coefficient is zero. For $|a|>1$, write $1-ae^{i\theta}=-ae^{i\theta}(1-a^{-1}e^{-i\theta})$. Then
\[
 \log|(1-ae^{i\theta})e^{ae^{i\theta}}|
 =\log|a|+\operatorname{Re}(ae^{i\theta})
 -\operatorname{Re}\sum_{m=1}^\infty\frac{a^{-m}e^{-im\theta}}m.
\]
Multiplication by $e^{-i\theta}$ and integration with measure $d\theta/(2\pi)$ leave only $a/2-1/(2\bar a)$. With $a=N\lambda_j(B(z))$, multiplication by $2/N$ gives the summand in \eqref{eq:strongfourier}. The case $|a|=1$ follows by dominated convergence along radii, since $|1-te^{i\theta}|^2\ge 2\theta^2/\pi^2$ for $1/2\le t<1$, $-\pi\le\theta\le\pi$. The tails of the logarithmic product converge uniformly on each circle by the estimate $|\log|(1-u)e^u||\le |u|^2$ for $|u|\le1/2$.

Fix $R\ge1$. For $|z|\le R$ and $t>0$, the counting function $q_z(t)=\#\{j:|\lambda_j(B(z))|>t\}$ satisfies $q_z(t)\le M_R/t$ by \eqref{eq:ballweyl}. By \eqref{eq:strongjensen} and Tonelli's theorem,
\begin{equation}\label{eq:strongmeanbound}
 0\le m_N(z)=\int_{1/N}^\infty q_z(t)\,\frac{dt}{t}\le M_R N.
\end{equation}
Let $q=q_z(1/N)\le M_R N$. If $q\le N$, the difference between $s_N(B(z))$ and the sum of the eigenvalues of modulus $>1/N$ has modulus at most $(N-q)/N\le1$. If $q>N$, its modulus is at most $M_R\sum_{j=N+1}^{q}1/j\le M_R\log M_R$. In addition,
\[
 \sum_{|\lambda_j(B(z))|>1/N}\frac1{N^2|\lambda_j(B(z))|}\le q/N\le M_R.
\]
By \eqref{eq:strongfourier},
\begin{equation}\label{eq:strongtrunc}
 |g_N(z)-s_N(B(z))|\le A_R:=1+M_R+M_R\log M_R\qquad(|z|\le R).
\end{equation}

For $z,v\in\C^2$ with $|v|=1$, and $t>0$ with $|z|+t\le R$, exclude the finitely many angles $\theta$ for which $d(z,Ne^{i\theta})=0$. For the remaining angles the submean inequality for the subharmonic function $\zeta\mapsto\log|d(z+\zeta v,Ne^{i\theta})|$ gives
\begin{multline*}
 \Delta(\theta):=\frac1{2\pi}\int_0^{2\pi}\log|d(z+te^{i\alpha}v,Ne^{i\theta})|\,d\alpha\\
 -\log|d(z,Ne^{i\theta})|\ge0
\end{multline*}
for almost every $\theta$. For fixed $N$, the positive part of the logarithm is uniformly bounded on $|z|\le R$. For the negative part, write $f(\theta)=\log|d(z,Ne^{i\theta})|$ and $f^\pm=\max(\pm f,0)$; then $\int f^-=\int f^+-2\pi m_N(z)\le\int f^+$ by \eqref{eq:strongmeanbound}. The positive and negative parts are Borel and have uniformly bounded integrals on the ball. In particular, $g_N$ is Borel, and the logarithm is absolutely integrable on the product of the two circles. By \eqref{eq:strongmeanbound},
\begin{align}
 &\left|\frac1{2\pi}\int_0^{2\pi}g_N(z+te^{i\alpha}v)\,d\alpha-g_N(z)\right|\notag\\
 &\quad\le \frac{1}{\pi N}\int_0^{2\pi}\Delta(\theta)\,d\theta\notag\\
 &\quad=\frac{2}{N}\left(\frac1{2\pi}\int_0^{2\pi}m_N(z+te^{i\alpha}v)\,d\alpha-m_N(z)\right)\notag\\
 &\quad\le 2M_R.\label{eq:strongcircle}
\end{align}
\end{proof}

\begin{lemma}\label{lem:meanstability}
Let $\Sigma$ be the unit sphere of $\R^4$, with normalized surface measure $\sigma$. Suppose that $F:\R^4\to\C$ is Borel measurable, bounded on $\Sigma$, odd and positively homogeneous of degree one. Suppose that for each $R\ge1$ there is $K_R\ge0$ such that
\begin{equation}\label{eq:meanspherehyp}
\left|\int_\Sigma F(z+tv)\,d\sigma(v)-F(z)\right|\le K_R\qquad(|z|+t\le R,\ t>0).
\end{equation}
There exists an absolute $b\ge1$ such that the distance in the supremum norm on $\Sigma$ from $F$ to the restrictions of real-linear maps $\R^4\to\C$ is at most $2K_{b+1}$.
\end{lemma}
\begin{proof}
Denote by $\mathcal M$ the space of real-linear maps $\R^4\to\C$ and put
\[
 \delta=\inf_{L\in\mathcal M}\sup_{v\in\Sigma}|F(v)-L(v)|<\infty.
\]
Fix $\varepsilon>0$ and choose $L\in\mathcal M$ such that $G=F-L$ satisfies $\sup_{v\in\Sigma}|G(v)|\le\delta+\varepsilon$. Then $G$ is odd, positively homogeneous, and satisfies \eqref{eq:meanspherehyp}, since real-linear maps have the spherical mean-value property. Let $\rho:\R^4\to[0,\infty)$ be a smooth radial function supported in the unit ball, with $\int_{\R^4}\rho=1$. Put $\rho_b(y)=b^{-4}\rho(y/b)$ for $b\ge1$, and $h=G*\rho_b$. Write $\rho_b(y)=\eta_b(|y|)$ and let $\omega_3$ denote the area of the unit sphere in $\R^4$. For $|z|\le1$ we have
\[
 h(z)-G(z)=\omega_3\int_0^b\eta_b(t)t^3
 \left(\int_\Sigma G(z+tv)\,d\sigma(v)-G(z)\right)dt.
\]
The weights in this integral are nonnegative and have integral one, so \eqref{eq:meanspherehyp} gives
\begin{equation}\label{eq:convspectral}
 |h(z)-G(z)|\le K_{b+1}.
\end{equation}
Since $G$ is odd and $\rho_b$ is even, $h(0)=0$. Positive homogeneity gives $|G(x)|\le(\delta+\varepsilon)|x|$ on $\R^4$. Differentiating the kernel, we have $D^2\rho_b(y)=b^{-6}(D^2\rho)(y/b)$, so $\int_{\R^4}\norm{D^2\rho_b(y)}\,dy=b^{-2}C_\rho$. For $|z|\le1$ and $|u|=1$,
\begin{align*}
 |\partial_u^2 h(z)|&\le\int_{\R^4}|G(z-y)|\,|\partial_u^2\rho_b(y)|\,dy\\
 &\le (\delta+\varepsilon)(b+1)b^{-2}C_\rho,
 \qquad C_\rho=\int_{\R^4}\|D^2\rho(y)\|\,dy.
\end{align*}
For $z\ne0$, Taylor's formula with integral remainder gives $h(z)-Dh(0)z=\int_0^1(1-t)D^2h(tz)[z,z]\,dt$. Since $(b+1)/(2b^2)\le1/b$ for $b\ge1$, we obtain
\[
 |h(z)-Dh(0)z|\le C_\rho(\delta+\varepsilon)/b\qquad(|z|\le1).
\]
Since $L+Dh(0)$ is real-linear, \eqref{eq:convspectral} implies
\[
 \delta\le K_{b+1}+C_\rho(\delta+\varepsilon)/b.
\]
Choose a fixed $b\ge\max(1,2C_\rho)$ and let $\varepsilon\downarrow0$. Then $\delta\le 2K_{b+1}$.
\end{proof}

\subsection{The additive defect}
\begin{proof}
Suppose $L_{\mathcal I}Q_{\mathcal I}(\norm S_{\mathcal I}+\norm T_{\mathcal I})\le1$. With $g_N$ as in Lemma~\ref{lem:fourier}, let $\Sigma=\{z\in\C^2:|z|=1\}$, with normalized surface measure $\sigma$. Define $F_N:\C^2\to\C$ by $F_N(0)=0$ and
\[
 F_N(z)=|z|g_N(z/|z|)\qquad(z\ne0).
\]
The function $F_N$ is Borel measurable and bounded on $\Sigma$ by Lemma~\ref{lem:fourier} and \eqref{eq:ballweyl}. By \eqref{eq:strongfourier}, $g_N(e^{i\alpha}z)=e^{i\alpha}g_N(z)$. Hence $F_N(az)=aF_N(z)$ for $a\in\C$. The positive-real homogeneity of $s_N$, with the specified ordering, and \eqref{eq:strongtrunc} for $R=1$ imply
\begin{equation}\label{eq:homogerror}
 |F_N(z)-s_N(B(z))|\le A_1|z|\qquad(z\in\C^2).
\end{equation}
Estimates \eqref{eq:strongtrunc}, \eqref{eq:strongcircle} and \eqref{eq:homogerror} yield
\[
 \left|\int_\Sigma F_N(z+tv)\,d\sigma(v)-F_N(z)\right|
 \le K_R\qquad(|z|+t\le R),
\]
where $K_R=2M_R+2A_R+2A_1R$. Indeed, for $|\xi|\le R$, \eqref{eq:strongtrunc} and \eqref{eq:homogerror} give $|F_N(\xi)-g_N(\xi)|\le A_R+A_1R$. Substitution into \eqref{eq:strongcircle} bounds the circle mean defect of $F_N$ by $K_R$. Integrating over $v\in\Sigma$ gives the spherical mean because the map $v\mapsto e^{i\alpha}v$ preserves $\sigma$ for every $\alpha$.

Lemma~\ref{lem:meanstability} gives $\delta_N\le 2K_{b+1}$, where $\delta_N$ is the distance from $F_N|_\Sigma$ to the restrictions of real-linear maps and $b$ is fixed independently of $N,S,T,X$. Writing $v_1=(1,0)$ and $v_2=(0,1)$, choose a real-linear map $L:\R^4\to\C$ with $\sup_{v\in\Sigma}|F_N(v)-L(v)|\le\delta_N+\varepsilon$. Subtracting the identity $L(v_1+v_2)=L(v_1)+L(v_2)$, using homogeneity and $|v_1+v_2|=\sqrt2$, and letting $\varepsilon\downarrow0$, we get
\[
 |F_N(v_1+v_2)-F_N(v_1)-F_N(v_2)|\le(2+\sqrt2)\delta_N.
\]
By \eqref{eq:homogerror}, the left-hand side of \eqref{eq:spectraldefect} is bounded by $(2+\sqrt2)(2K_{b+1}+A_1)$ under the normalization. For $S,T$ not both zero, apply this bound to $S/a,T/a$, where $a=L_{\mathcal I}Q_{\mathcal I}(\norm S_{\mathcal I}+\norm T_{\mathcal I})$. Positive homogeneity of $s_N$ proves \eqref{eq:spectraldefect} with $C_{\mathcal I}=CL_{\mathcal I}Q_{\mathcal I}$ and an absolute constant $C$. If $S=T=0$ the estimate is immediate. The constants in \eqref{eq:spectralweak} and \eqref{eq:entropy-eigen} and the quasi-triangle constants for $\mathcal W_1$ and $\mathcal E_1$ are absolute; hence so are the constants in \eqref{eq:spectraldefect} for these two ideals.
\end{proof}

\begin{proposition}\label{prop:sharpdefect}
In general, the error in \eqref{eq:spectraldefect} does not tend to zero as $N\to\infty$, even for commuting positive operators in $\mathcal L_{1,\infty}(\ell_2)$.
\end{proposition}
\begin{proof}
On $\ell_2(\C)$, define diagonal operators $S,T:\ell_2(\C)\to\ell_2(\C)$ by
\[
 \begin{aligned}
 Se_{2j-1}&=j^{-1}e_{2j-1}, & Se_{2j}&=0,\\
 Te_{2j-1}&=0, & Te_{2j}&=j^{-1}e_{2j}\qquad(j\ge1).
 \end{aligned}
\]
Both have singular values $1/j$, $j\ge1$, and the nonzero eigenvalues of $S+T$ are $1/j$, each repeated twice. Writing $H_n=\sum_{j=1}^n j^{-1}$, we obtain
\[
 s_{2n}(S+T)-s_{2n}(S)-s_{2n}(T)
 =2(H_n-H_{2n})=-2\sum_{j=n+1}^{2n}\frac1j\longrightarrow-2\log 2,
\]
by the Riemann sum for $\int_1^2 t^{-1}\,dt$.
\end{proof}

\section{Proof of Theorem~\ref{thm:trace}}
\begin{proof}
Let $\tau$ be a trace on a norm-closed ideal $\A$ and let $T\in\A(X,X)$, where $X\ne\{0\}$. Put $E=c_0(\N_0,X)$. For $n\in\N_0$, define $d(n)$ by
\[
 2^{d(n)}\le n+1<2^{d(n)+1}.
\]
Define $D\colon E\to E$ by $(Dx)_n=2^{-d(n)}Tx_n$ for $x=(x_n)_{n\in\N_0}\in E$. Let $J_n\colon X\to E$ be the $n$-th coordinate embedding and $P_n\colon E\to X$ the $n$-th coordinate projection. For every $N\in\N_0$ the operator
\[
 D_N=\sum_{n=0}^N2^{-d(n)}J_nTP_n
\]
belongs to $\A(E,E)$, by the ideal property, and
\[
 \norm{D-D_N}\le \norm{T}\sup_{n>N}2^{-d(n)}\longrightarrow0.
\]
Hence $D\in\A(E,E)$.

For $i=1,2$, define $U_i,V_i\colon E\to E$ by
\[
 (U_i x)_{2n+i}=x_n,\quad (U_i x)_j=0\ \text{if }j\notin\{2n+i:n\in\N_0\},\qquad (V_i x)_n=x_{2n+i}.
\]
We have $\norm{U_i}=\norm{V_i}=1$ and $V_iU_i=I_E$. Since $d(2n+i)=d(n)+1$,
\begin{equation}\label{eq:duplication}
 D=J_0TP_0+\tfrac12 U_1DV_1+\tfrac12 U_2DV_2.
\end{equation}
For $A,B\in\Lop(E,E)$ write $[A,B]=AB-BA$. By \eqref{eq:duplication} and $V_iU_i=I_E$,
\[
 J_0TP_0=\tfrac12[DV_1,U_1]+\tfrac12[DV_2,U_2],
 \qquad DV_i\in\A(E,E)\quad(i=1,2).
\]
By \eqref{eq:trace},
\begin{align*}
 \tau_X(T)&=\tau_X(P_0J_0T)=\tau_E(J_0TP_0)\\
 &=\tfrac12\sum_{i=1}^2\big(\tau_E(DV_iU_i)-\tau_E(U_iDV_i)\big)=0.
\end{align*}

\end{proof}

\section{Dyadic eigenvalue sums and spectral traces}

For a complex quasi-Banach ideal $\mathcal I$ as in Theorem~\ref{thm:spectraldefect}, let $L_{\mathcal I}$ be the constant in \eqref{eq:eigenuniform}. For each complex Banach space $X$ and $T\in\mathcal I(X,X)$, put $b(T)=(\sum_{j\in \Delta_k}\lambda_j(T))_{k\ge0}$. By \eqref{eq:eigenuniform}, $b(T)\in\ell_\infty(\N_0)$. Write $\mathcal R=(I_{\ell_\infty(\N_0)}-S_+)\ell_\infty(\N_0)$.
\begin{proposition}\label{prop:dyadic}
The maps $T\mapsto b(T)+\mathcal R$ from $\mathcal I(X,X)$ to the algebraic quotient $\ell_\infty(\N_0)/\mathcal R$ are complex-linear, independent of the ordering at ties, vanish on finite-rank operators and satisfy the cyclic identity \eqref{eq:trace}. Thus every shift-invariant linear form $\psi$ on $\ell_\infty(\N_0)$ defines a singular trace $\tau_X^\psi(T)=\psi(b(T))$ on $\mathcal I$. If $\psi$ is bounded (with norm $\norm\psi$ as a functional on $\ell_\infty(\N_0)$), then $|\tau_X^\psi(T)|\le L_{\mathcal I}\norm\psi\norm T_{\mathcal I}$.

If the diagonal operator $D:\ell_2\to\ell_2$, $De_j=j^{-1}e_j$, belongs to $\mathcal I(\ell_2,\ell_2)$, then $\mathcal I(\ell_2,\ell_2)=\mathcal L_{1,\infty}(\ell_2)$ as sets and every trace on this Hilbert space ideal has a unique spectral extension to $\mathcal I$.
\end{proposition}
\begin{proof}
By \eqref{eq:eigenuniform},
\[
 |b(T)_k|\le L_{\mathcal I}\norm T_{\mathcal I}\sum_{j=2^k}^{2^{k+1}-1}j^{-1}\le L_{\mathcal I}\norm T_{\mathcal I}.
\]
As in \cite[Lemma~6.1]{SSUZ2015}, bounded partial sums give an algebraic shift difference. Indeed, if $u=p-S_+p$ with $p\in\ell_\infty(\N_0)$, then $\sum_{h=0}^k u_h=p_k$, and the converse follows by taking $p_k=\sum_{h=0}^k u_h$. The partial sums of $b(S+T)-b(S)-b(T)$ are the defects in \eqref{eq:spectraldefect} at $N=2^{k+1}-1$, hence the difference belongs to $\mathcal R$. For a scalar $a\ne0$, the discrepancy between $s_N(aT)$ and $as_N(T)$ is at most $2|a|N|\lambda_N(T)|$, and the same estimate with $a=1$ applies to a change of order at ties. For $a=0$ the discrepancy is zero. By \eqref{eq:eigenuniform} these discrepancies are bounded in $N$. Finite-rank operators give finitely supported block sequences. If $A\in\mathcal I(X,Y)$ and $B\in\Lop(Y,X)$, the nonzero eigenvalues of $AB$ and $BA$ coincide with their algebraic multiplicities. These facts give the quotient identities. Every shift-invariant form annihilates $\mathcal R$, and the estimate for bounded forms follows from the bound on $b(T)$.

Suppose $D\in\mathcal I(\ell_2,\ell_2)$. Every member of the Hilbert weak trace class factors as $UDV$ with bounded $U,V$, by the singular value decomposition and the bound on its singular values. Conversely, the modulus of any Hilbert space operator in $\mathcal I$ belongs to $\mathcal I$ by polar decomposition; applying \eqref{eq:eigenuniform} to the modulus proves the reverse inclusion.
For $u=(u_k)_{k\ge0}\in\ell_\infty(\N_0)$ define $D_u:\ell_2\to\ell_2$ by $D_ue_j=2^{-k}u_ke_j$ for $j\in \Delta_k$. Its diagonal entries in the given order have modulus at most $2\norm u_\infty/j$, so $D_u$ belongs to the weak trace class. Reordering by modulus changes each initial sum by at most $4\norm u_\infty$: each newly included entry at cutoff $N$ has modulus at most $2\norm u_\infty/N$, as does each displaced entry, and at most $N$ entries are replaced. Consequently $b(D_u)-u\in\mathcal R$. Taking $u=b(T)$ proves spectrality, and taking arbitrary $u$ proves injectivity of $\psi\mapsto\tau^\psi$. The correspondence of \cite[Theorems~4.1 and~6.3]{SSUZ2015} gives existence for every Hilbert space trace. Spectrality determines its value at $T$ from its value at $D_{b(T)}$, proving uniqueness.
\end{proof}

\section{Traces on generalized approximation ideals}
Fix $1<r\le\infty$ and let $\psi:\ell_\infty(\N_0)\to\K$ be a shift-invariant linear form, not necessarily continuous. For $1\le q<\infty$, the isomorphism $W_q:\ell_\infty(\N_0)\to d_{q,\infty}$, $(W_qb)_h=2^{-h/q}b_h$, satisfies $S_+W_q=2^{1/q}W_qS_+$. Thus $\psi=\phi\circ W_q$ gives a bijection between the $2^{-1/q}S_+$-invariant linear forms $\phi$ on $d_{q,\infty}$ and the shift-invariant linear forms $\psi$ on $\ell_\infty(\N_0)$ (\cite[Lemma~1.22]{Pietsch2023}). Taking $q=r'$, we may write the traces in Theorems~2.4 and~2.8 of \cite{Pietsch2023} (the traces in Problems~11 and~15) as
\begin{equation}\label{eq:generatedtrace}
 \begin{gathered}
 \tau_X(T)=\psi((\operatorname{tr}T_h)_{h\ge0}),\qquad T=\sum_{h\ge0}T_h,\\
 \rank T_h\le2^h,\qquad\norm{T_h}_{\A}\le C_T 2^{-h/r'},
 \end{gathered}
\end{equation}
where $\A=\mathcal W_r$ or $\A=\mathcal P_{r,2}$ (in the latter case $r\ge2$). Their domains are $\mathcal J_r^{\mathrm W}(X,X)$ and $\mathcal J_r^{\mathrm P}(X,X)$. Here $\operatorname{tr}F$ is the ordinary matrix trace of the restriction of a finite-rank endomorphism $F$ to any finite-dimensional subspace containing its range; it is also the sum of its eigenvalues with algebraic multiplicity (of its complexification over $\R$).
\begin{lemma}\label{lem:blockrep}
If $\A$ is a quasi-Banach operator ideal and $1\le q<\infty$, then $T\in\A_{d_{q,\infty}}^{\APP}(X,Y)$ if and only if it has a representation $T=\sum_{h\ge0}T_h$ in $\A(X,Y)$ with $\rank T_h\le2^h$ and $\norm{T_h}_\A\le M2^{-h/q}$ for some $M$.
\end{lemma}
\begin{proof}
If $a_{2^h}(T\mid\A)\le M2^{-h/q}$ for some $M>0$, choose finite-rank $F_h$ of rank less than $2^h$ with $\norm{T-F_h}_\A\le2M2^{-h/q}$ (take $F_0=0$). Set $T_0=T_1=0$ and $T_h=F_{h-1}-F_{h-2}$ for $h\ge2$. Then $\rank T_h<2^{h-1}+2^{h-2}\le2^h$. The quasi-triangle inequality gives
\[
 \norm{T_h}_\A\le 2Q_\A M(2^{-(h-1)/q}+2^{-(h-2)/q})\le C_{\A,q}M2^{-h/q},
\]
where $Q_\A$ is the uniform quasi-triangle constant. Since $\sum_{h=0}^k T_h=F_{k-1}$ for $k\ge2$, the series converges to $T$ in $\A(X,Y)$. The converse follows from Lemma~\ref{lem:blockapprox}.
\end{proof}

\begin{theorem}[Problems 11 and 15]\label{thm:spectrality}
Every trace on $\mathcal J_r^{\mathrm W}$ ($1<r\le\infty$) or $\mathcal J_r^{\mathrm P}$ ($2\le r\le\infty$) given by \eqref{eq:generatedtrace} is spectral. For every complex Banach space $X$ and every endomorphism $T$ in the corresponding ideal component,
\begin{equation}\label{eq:traceblockformula}
 \tau_X(T)=\psi\left(\left(\sum_{j\in \Delta_k}\lambda_j(T)\right)_{k\ge0}\right).
\end{equation}
The same assertion over $\R$ holds with the real parts of the eigenvalues of the complexification and a real-linear shift-invariant form $\psi$.
\end{theorem}
\subsection*{Proof of Theorem~\ref{thm:spectrality}}
\begin{proof}
Over $\C$, for $B\in\mathcal P_{r,2}(X,Y)$,
\[
 x_n(B)\le n^{-1/r}\pi_{r,2}(B)\qquad(2\le r<\infty);
\]
see \cite[Theorem~2.7.4]{Pietsch1987}. Indeed, let $U:\ell_2\to X$ be a contraction and $0<\eta<a_n(BU)$. If $P$ is the orthogonal projection onto a subspace of dimension $i-1<n$, then $\norm{BU(I-P)}\ge a_i(BU)\ge a_n(BU)$. Thus one can choose orthonormal vectors $u_1,\ldots,u_n$ with $\norm{BUu_i}>\eta$. It follows that $n^{1/r}\eta\le\pi_{r,2}(B)$. Let $\eta\uparrow a_n(BU)$ and take the supremum over $U$.  For either ideal in \eqref{eq:generatedtrace} we therefore have $\norm{T_h}_{\mathcal W_r}\le C'_T2^{-h/r'}$.
Choose $0<p\le1$ and an equivalent $p$-norm on $\mathcal W_r$ by the Aoki--Rolewicz theorem. With equivalence constants absorbed into $C_r$, the estimate for the tail is
\[
 \norm{\sum_{h>k}T_h}_{\mathcal W_r}\le C_r C'_T\left(\sum_{h=k+1}^\infty2^{-hp/r'}\right)^{1/p}
 =\frac{C_r C'_T}{(1-2^{-p/r'})^{1/p}}2^{-(k+1)/r'}.
\]
This estimate also proves convergence in $\mathcal W_r$, since $r'<\infty$. Thus there is $C''_T$ independent of $k$ such that for $R_k=\sum_{h=0}^k T_h$ and $V_k=T-R_k$,
\begin{equation}\label{eq:tailw}
 \rank R_k\le 2^{k+1}-1,\qquad \norm{V_k}_{\mathcal W_r}\le C''_T 2^{-(k+1)/r'}.
\end{equation}
More generally, a sum $V=\sum_{h\ge0}U_h$ with $\rank U_h\le2^h$ and $\norm{U_h}_{\mathcal W_r}\le C'_T2^{-h/r'}$ satisfies $\norm V_{\mathcal W_1}\le C_r C'_T$. Choose $p\in(0,1]$ and an equivalent $p$-norm on $\mathcal W_r$. For $l\ge2$, the sum $F=\sum_{h=0}^{l-2}U_h$ has rank $<2^{l-1}$, and the $p$-triangle inequality bounds $\norm{V-F}_{\mathcal W_r}$ by $C_r C'_T2^{-(l-1)/r'}$. Since $\rank F<2^{l-1}$, for every contraction $U:\ell_2\to X$, $\rank(FU)<2^{l-1}$. The approximation-number inequality $a_{m+n-1}(P+Q)\le a_m(P)+a_n(Q)$ gives $a_{2^l-1}(VU)\le a_{2^{l-1}}((V-F)U)$. By monotonicity and the supremum over $U$, we get
\[
 x_{2^l}(V)\le x_{2^{l-1}}(V-F)
 \le 2^{-(l-1)/r}\norm{V-F}_{\mathcal W_r}
 \le 2 C_r C'_T 2^{-l}.
\]
The terms at $l=0,1$ are bounded by $2\norm V_{\mathcal W_r}$. Applying the uniform estimate to $T$ and $V_k$ (with zero summands for $h\le k$), and using the quasi-triangle inequality, we obtain $\sup_k(\norm{V_k}_{\mathcal W_1}+\norm{R_k}_{\mathcal W_1})<\infty$.

For $1<r<\infty$, the Weyl eigenvalue inequality \cite[Theorem~3.6.2]{Pietsch1987} implies $|\lambda_j(V_k)|\le C_r\norm{V_k}_{\mathcal W_r}j^{-1/r}$. For $r=\infty$, use $|\lambda_j(V_k)|\le\norm{V_k}$. By \eqref{eq:tailw}, with $N_k=2^{k+1}-1$,
\begin{equation}\label{eq:tailspectral}
 |s_{N_k}(V_k)|\le C_r\norm{V_k}_{\mathcal W_r}\sum_{j=1}^{N_k} j^{-1/r}
 \le C_{r,T}\qquad(k\ge0),
\end{equation}
where the last inequality follows from $\sum_{j=1}^n j^{-1/r}\le r'n^{1/r'}$. Estimates \eqref{eq:spectraldefect}, \eqref{eq:tailw} and \eqref{eq:tailspectral} yield
\begin{equation}\label{eq:boundedpartials}
 \sup_{k\ge0}\left|\sum_{h=0}^k\operatorname{tr}T_h-\sum_{j=1}^{2^{k+1}-1}\lambda_j(T)\right|<\infty.
\end{equation}
Indeed, $s_{N_k}(R_k)=\operatorname{tr}R_k=\sum_{h=0}^k\operatorname{tr}T_h$, and the additive defect for $R_k,V_k$ is uniformly bounded.

The sequence $b=(\sum_{j\in \Delta_h}\lambda_j(T))_{h\ge0}$ is bounded, since by \eqref{eq:spectralweak}
\[
 |b_h|\le C_0\norm T_{\mathcal W_1}\sum_{j=2^h}^{2^{h+1}-1}\frac1j\le C_0\norm T_{\mathcal W_1}.
\] The sequence $a=(\operatorname{tr}T_h)_{h\ge0}$ is bounded as well: for $r<\infty$ the Weyl eigenvalue inequality gives $|\operatorname{tr}T_h|\le C_r\norm{T_h}_{\mathcal W_r}\sum_{j=1}^{2^h} j^{-1/r}\le C_r r' C_T'$ and for $r=\infty$ we use $|\operatorname{tr}T_h|\le 2^h\norm{T_h}\le C_T$. By \eqref{eq:boundedpartials}, $w=(\sum_{h=0}^k(a_h-b_h))_{k\ge0}$ belongs to $\ell_\infty(\N_0)$ and
\[
 a-b=w-S_+w,\qquad \psi(a-b)=\psi(w)-\psi(S_+w)=0.
\]
This gives \eqref{eq:traceblockformula} for arbitrary shift-invariant $\psi$. For $c=(c_k)_{k\ge0}\in d_{1,\infty}$, let $Q_k:\ell_2\to\ell_2$ be the orthogonal projection onto the coordinates in $\Delta_k$. If $M=\norm c_{d_{1,\infty}}$, then $|c_k|\le M2^{-k}$ and $\rank(c_kQ_k)\le2^k$. For $\A=\mathcal W_r$ the bound $\norm{Q_k}_\A\le 2^{k/r}$ follows from $x_n(Q_k)\le1$ and $x_n(Q_k)=0$ for $n>2^k$. For $\A=\mathcal P_{r,2}$, if $U:\ell_2^m\to\ell_2$ is a contraction, then $\norm{Q_kUe_j}\le1$ and
\[
 \sum_{j=1}^m\norm{Q_kUe_j}^r\le\sum_{j=1}^m\norm{Q_kUe_j}^2
 =\sum_{i\in \Delta_k}\norm{U^*e_i}^2\le2^k.
\]
The definition of $\pi_{r,2}$ gives the same bound (and $\norm{Q_k}=1$ if $r=\infty$). Hence
\[
 \norm{c_kQ_k}_\A\le M2^{-k/r'},\qquad \operatorname{tr}(c_kQ_k)=2^kc_k.
\]
The series $D_c=\sum_kc_kQ_k$ converges in $\A$. Lemma~\ref{lem:blockapprox} gives
\[
 D_c\in\A_{d_{r',\infty}}^{\APP}(\ell_2,\ell_2).
\]
By \eqref{eq:generatedtrace},
\[
 \tau_{\ell_2}(D_c)=\psi((2^k c_k)_{k\ge0}).
\]
For the spectral choice $c_k=2^{-k}\sum_{j\in \Delta_k}\lambda_j(T)$, this is \eqref{eq:traceblockformula}. Hence the trace is spectral in the sense of \cite[Subsection~2.4]{Pietsch2023}.

For real spaces use the complexification \eqref{eq:complexification}. Let $B\in\Lop(X,Y)$ be real. For a contraction $U:\ell_2(\C)\to X_\C$, write $U(u)=A_1u+iA_2u$ for $u\in\ell_2(\R)$, where $A_1,A_2:\ell_2(\R)\to X$ are contractions. Given $\varepsilon>0$, choose real finite-rank maps $R_i$ of rank less than $n$ such that $\norm{BA_i-R_i}\le x_n(B)+\varepsilon$ for $i=1,2$. Their complexifications preserve the operator norm when both spaces use \eqref{eq:complexification}. On the domain $\ell_2(\C)$, replacing that norm by the usual Hilbert norm can only decrease the operator norm. The complex operator $(R_1)_\C+i(R_2)_\C$ has rank at most $2n-2$ and approximates $B_\C U$ with error at most $2(x_n(B)+\varepsilon)$. Taking the infimum, then the supremum over $U$, and letting $\varepsilon\downarrow0$ gives $x_{2n-1}(B_\C)\le2x_n(B)$. Thus $\norm{B_\C}_{\mathcal W_r}\le 2^{1+1/r}\norm B_{\mathcal W_r}$ for $1\le r\le\infty$. The ranks of real finite-rank operators are unchanged by complexification, as are their traces. The complexified summands have the required rank and $\mathcal W_r$-quasi-norm estimates. Applying \eqref{eq:boundedpartials} to the complexifications of the representation in \eqref{eq:generatedtrace} and taking real parts proves that $(\operatorname{tr}T_h-\sum_{j\in \Delta_h}\operatorname{Re}\lambda_j(T_\C))_{h\ge0}$ is the difference of a bounded sequence and its forward shift.

The real-linear shift-invariance of $\psi$ proves the real version of \eqref{eq:traceblockformula}; the real dyadic diagonal with entries $c_k=2^{-k}\sum_{j\in \Delta_k}\operatorname{Re}\lambda_j(T_\C)$ has the same trace by its block representation.
\end{proof}

\begin{remark*}
The logarithmically normalized trace on the weak Weyl ideal constructed in \cite{Companion2026} is bounded. By \eqref{eq:spectraldefect}, the construction in Section~\ref{sec:entropytrace} also works on $\mathcal W_1$ as well as on $\mathcal E_1$; the two ideals are distinguished in Theorem~\ref{thm:entweyldifferent}.
\end{remark*}

\section{Singular traces on entropy ideals}\label{sec:entropytrace}

\begin{lemma}\label{lem:hilbertideals}
For every Hilbert space $H$ over either scalar field, $\mathcal E_1(H,H)=\mathcal W_1(H,H)=\Lop_{d_{1,\infty}}^{\APP}(H,H)=\mathcal L_{1,\infty}(H)$, with equivalent quasi-norms.
\end{lemma}
\begin{proof}
On a Hilbert space $H$, for a compact operator $T:H\to H$ of rank at least $n$, the volume argument in the span of the first $n$ left singular vectors gives $e_n(T)\ge a_n(T)/2$: the image of the unit ball projects onto a set containing the ball of radius $a_n(T)$ in that subspace, and a cover by $2^{n-1}$ balls has total volume at most $2^{n-1}(e_n(T)+\varepsilon)^D$ times the unit ball volume, where $D=n$ or $D=2n$. If $\rank T<n$, the inequality is trivial. Equation \eqref{eq:carlcomparison} with $\beta=1$ gives the converse comparison of the weak ideal quasi-norms. All four ideals in the statement consist of compact operators, by Proposition~\ref{thm:weylcompact}, the definition of the entropy ideal, and convergence of approximation numbers to zero. Since $x_n(T)=a_n(T)=\sigma_n(T)$ for compact operators on $H$, and the dyadic and full suprema are equivalent, the stated equalities follow.
\end{proof}

Problem~18 of \cite[p.~31]{Pietsch2023} is to find shift-monotone sequence ideals whose entropy ideals admit nonzero singular traces. Every trace on the weak trace class of $\ell_2$ has a spectral extension to $\mathcal E_1$. On the weak trace class, all traces are given by shift-invariant forms on dyadic eigenvalue sums \cite[Theorems~4.1 and~6.3]{SSUZ2015}.

\begin{theorem}[Problem 18]\label{thm:entropytrace}
Let $\psi:\ell_\infty(\N_0)\to\K$ be a linear form satisfying $\psi\circ S_+=\psi$, with no continuity assumption. Over $\C$ the formula
\begin{equation}\label{eq:entropydyadic}
 \tau_X^\psi(T)=\psi\left(\left(\sum_{j=2^k}^{2^{k+1}-1}\lambda_j(T)\right)_{k\ge0}\right),
 \qquad T\in\mathcal E_1(X,X),
\end{equation}
defines a singular spectral trace on $\mathcal E_1$. Over $\R$ the same conclusion holds with the real parts of the eigenvalues of the complexification. The map $\psi\mapsto\tau^\psi$ is injective, and $\tau^\psi$ is bounded whenever $\psi$ is bounded. Its restrictions to $\ell_2$ exhaust the traces on the weak trace class $\mathcal L_{1,\infty}(\ell_2)$. Every trace on that class has a unique spectral extension to $\mathcal E_1$.

In particular, for each free ultrafilter $\mathcal U$ on $\N$, the formula
\begin{equation}\label{eq:entropy-trace}
 \tau_X(T)=\lim_{\substack{N\to\mathcal U\\N\ge2}}\frac{1}{\log N}\sum_{j=1}^N\lambda_j(T)
\end{equation}
defines a bounded singular trace over $\C$ (and over $\R$ after taking real parts), normalized by $\tau_{\ell_2}(D)=1$ for $De_j=j^{-1}e_j$.
\end{theorem}

\subsection*{Proof of Theorem~\ref{thm:entropytrace}}
\begin{proof}
Let $\K=\C$. By \eqref{eq:entropy-eigen}, $\mathcal E_1$ has eigenvalue type $\ell_{1,\infty}$, with $L_{\mathcal E_1}\le\sqrt2$ for the unnormalized quasi-norm. The diagonal $D=\operatorname{diag}(1/j)_{j\ge1}$ belongs to $\mathcal E_1$ by \eqref{eq:carlcomparison}. Proposition~\ref{prop:dyadic} gives the complex assertions concerning \eqref{eq:entropydyadic}, including boundedness for bounded $\psi$, injectivity and unique spectral extension.

For real spaces we use \eqref{eq:complexification}. Since $x+iy\in B_{X_\C}$ implies $x,y\in B_X$, two coverings of $T(B_X)$ by $2^{n-1}$ balls of radius $\varepsilon>e_n(T)$ give a covering of $T_\C(B_{X_\C})$ by $2^{2n-2}$ balls of radius $2\varepsilon$ centered at sums $u+iv$. Hence $e_{2n-1}(T_\C)\le2e_n(T)$ and $\norm{T_\C}_{\mathcal E_1}\le4\norm T_{\mathcal E_1}$. Taking real parts in the identities for the dyadic block sums proves the real assertion, including injectivity by using real diagonals.

By Lemma~\ref{lem:hilbertideals}, the real Hilbert space component of $\mathcal E_1$ is $\mathcal L_{1,\infty}(\ell_2(\R))$. Let $\rho$ be a real-linear trace on that component. For the usual complex Hilbert space $H=\ell_2(\C)$, let $J:H\to H$ be coordinatewise conjugation. In this paragraph, complexifications of operators on $\ell_2(\R)$ act on $H$ with its Hilbert norm. Each $Q\in\mathcal L_{1,\infty}(H)$ can be written uniquely as $Q=A_\C+iB_\C$, where $A,B$ are real operators in $\mathcal L_{1,\infty}(\ell_2(\R))$. Indeed, $(Q+JQJ)/2$ and $(Q-JQJ)/(2i)$ commute with $J$ and belong to the complex ideal. Restricting their finite-rank approximations, after averaging with conjugation, gives real approximations of rank at most twice the complex rank and no larger error. Thus their restrictions belong to the real weak trace class. Conversely, the usual Hilbert complexification preserves the singular values of a real compact operator. Define $\rho_\C(Q)=\rho(A)+i\rho(B)$. This is complex-linear, and expanding the products of $A_\C+iB_\C$ with an arbitrary bounded complex operator in real and imaginary parts proves the trace identity for $\rho_\C$ from that for $\rho$. By \cite[Theorems~4.1 and~6.3]{SSUZ2015}, $\rho_\C$ is given by a complex shift-invariant form $\psi_\C$ applied to the dyadic eigenvalue sums. For every bounded real sequence $u$, the diagonal $D_u$ of Proposition~\ref{prop:dyadic} is real and $\psi_\C(u)=\rho_\C((D_u)_\C)=\rho(D_u)\in\R$. Hence $\psi_\C$ restricts to a real shift-invariant form $\psi$ and $\operatorname{Re}\psi_\C(v)=\psi(\operatorname{Re}v)$ for all bounded complex sequences $v$. Restricting the formula for $\rho_\C$ to real operators gives precisely the asserted real formula.

Over either field, two spectral traces on $\mathcal E_1$ agreeing on its Hilbert space component agree everywhere, since both have the same value at $T$ as at its associated dyadic diagonal. For $N\ge2$ and $\K=\C$, \eqref{eq:entropy-eigen} gives
\[
 \frac{|s_N(T)|}{\log N}\le\sqrt2\norm T_{\mathcal E_1}\frac{1+\log N}{\log N}.
\]
For $\K=\R$, the complexification estimate above gives
\[
 |\lambda_j(T_\C)|\le\frac{4\sqrt2}{j}\norm T_{\mathcal E_1},
 \qquad
 \frac{|s_N(T_\C)|}{\log N}\le4\sqrt2\norm T_{\mathcal E_1}
 \frac{1+\log N}{\log N}.
\]
By \eqref{eq:spectraldefect} its additive defect tends to zero, and the uniform bound on the discrepancy at ties proves homogeneity after taking the ultralimit. The cyclic identity and singularity follow as for \eqref{eq:entropydyadic}. The diagonal $D$ belongs to $\mathcal E_1$ by \eqref{eq:carlcomparison} with $\beta=1$ and satisfies
\[
 \tau_{\ell_2}(D)=\lim_{N\to\infty}\frac{1}{\log N}\sum_{j=1}^N\frac1j=1.
\]
Over the real field take the real part of the same formula applied to $T_\C$. For the real diagonal $D$, the complexified eigenvalues are still $1/j$.
\end{proof}

\begin{remark*}
Every trace on the weak trace class of $\ell_2$ has a unique spectral extension to $\mathcal W_1$. Over $\C$ this follows from Proposition~\ref{prop:dyadic}, since $\mathcal W_1$ contains $\operatorname{diag}(1/j)_{j\ge1}$ on $\ell_2$. Over $\R$ the same conclusion follows by complexification as in the preceding proof, using the Weyl number comparison in the proof of Theorem~\ref{thm:spectrality}. The bounded singular spectral traces constructed in \cite{Companion2026} settle Problem~16 of \cite{Pietsch2023}.
\end{remark*}
\begin{proposition}\label{prop:individual}
For the traces of Theorems~\ref{thm:spectrality} and~\ref{thm:entropytrace}, the dyadic averages in the definition of spectrality can be replaced by the individual eigenvalues (their real parts over $\R$).
\end{proposition}
\begin{proof}
Let $d_j=\lambda_j(T)$ over $\C$ and $d_j=\operatorname{Re}\lambda_j(T_\C)$ over $\R$. In each case $|d_j|\le M/j$ for some $M<\infty$. Put $D=\operatorname{diag}(d_j)_{j\ge1}$ on $\ell_2$ and $D_h=DQ_h$, where $Q_h:\ell_2\to\ell_2$ is the orthogonal coordinate projection onto $\Delta_h$. For the ideals of Theorem~\ref{thm:spectrality}, the ideal inequality and the estimate on $\norm{Q_h}_\A$ in its proof give $\norm{D_h}_\A\le M2^{-h/r'}$. Since $\rank D_h\le2^h$, Lemma~\ref{lem:blockapprox} gives membership in the corresponding approximation ideal, and $\operatorname{tr}D_h=\sum_{j\in \Delta_h}d_j$ gives equality of traces. For Theorem~\ref{thm:entropytrace}, $a_n(D)\le M/n$, so $D\in\mathcal E_1(\ell_2,\ell_2)$ by \eqref{eq:carlcomparison}. Reordering its diagonal entries by decreasing modulus changes each partial sum by at most $2M$, by the argument in Proposition~\ref{prop:dyadic}. The difference of the two dyadic sum sequences belongs to $\mathcal R$, proving $\tau_{\ell_2}^\psi(D)=\tau_X^\psi(T)$.
\end{proof}

\section{The weak entropy and weak Weyl ideals}
The weak entropy and weak Weyl ideals coincide on Hilbert spaces by Lemma~\ref{lem:hilbertideals}. They are incomparable on Banach spaces.

\begin{theorem}\label{thm:entweyldifferent}
Over either scalar field,
\[
 \mathcal E_1\not\subseteq\mathcal W_1,\qquad
 \mathcal W_1\not\subseteq\mathcal E_1.
\]
Both noninclusions hold for operators between separable Banach spaces. Moreover, $\mathcal E_1$ is not of the form $\Lop_Z^{\APP}$ for any shift-monotone sequence ideal $Z$.
\end{theorem}
\subsection*{Proof of Theorem~\ref{thm:entweyldifferent}}
\begin{proof}
For a power of two $d\ge2$, let
\[
 U_d:\ell_2^d\to\ell_\infty^d,\quad U_dx=x,\qquad
 V_d:\ell_\infty^d\to\ell_2^d,\quad V_dx=x.
\]
There are absolute constants $c,C>0$ such that
\begin{align}
 \norm{U_d}_{\mathcal W_1}&\ge cd,
 &c\sqrt d\le\norm{U_d}_{\mathcal E_1}&\le C\sqrt d,\label{eq:Ucomparison}\\
 \norm{V_d}_{\mathcal W_1}&\le d,
 &\norm{V_d}_{\mathcal E_1}&\ge cd^{3/2}.\label{eq:Vcomparison}
\end{align}
For $F:\ell_2^d\to\ell_\infty^d$ of rank $<n$, the rows of $F$ are represented by vectors in a subspace $M\subset\ell_2^d$ of dimension at most $n-1$. Let $P$ be the orthogonal projection onto $M$. Then
\begin{align*}
 \norm{U_d-F}&\ge\max_{1\le j\le d}\norm{(I-P)e_j}_2\\
 &\ge \left(\frac1d\sum_{j=1}^d\norm{(I-P)e_j}_2^2\right)^{1/2}
 \ge\sqrt{1-(n-1)/d}.
\end{align*}
As $x_n(U_d)=a_n(U_d)$, taking $n=d/2$ proves the first inequality of \eqref{eq:Ucomparison}.

Over $\R$, Sch\"utt's estimates \cite{Schuett1984} give
\[
 e_n(U_d^\R)\asymp
 \begin{cases}
  1, & 1\le n\le\log_2 d,\\
  \displaystyle\left(\frac{\log_2(1+d/n)}{n}\right)^{1/2},
      & \log_2 d\le n\le d,\\
  d^{-1/2}2^{-(n-1)/d}, & n\ge d,
 \end{cases}
\]
with absolute equivalence constants. Since $\log_2 d\lesssim\sqrt d$,
$n\log_2(1+d/n)\le d/\log 2$ and
$\sup_{t\ge1}t2^{-t}<\infty$, these estimates imply
$\sup_n n e_n(U_d^\R)\le C\sqrt d$. Taking $n=d$ gives the reverse
bound. Over $\C$, taking sums of pairs of centers of real covers yields
$e_{2n-1}(U_d^\C)\le 2e_n(U_d^\R)$, so that
$\norm{U_d^\C}_{\mathcal E_1}\le4\norm{U_d^\R}_{\mathcal E_1}$.
Taking real parts of the centers of a complex cover gives
$e_n(U_d^\R)\le e_n(U_d^\C)$. This proves the entropy estimates in
\eqref{eq:Ucomparison} over either field.

For the first inequality in \eqref{eq:Vcomparison}, let $A:\ell_2\to\ell_\infty^d$ be a contraction. Each row of $A$ has Hilbert norm at most one. Therefore
\[
 \sum_{j\ge1}\norm{V_dAe_j}_2^2\le d,
 \qquad x_n(V_d)\le\sqrt{d/n}.
\]
Here we used the Hilbert--Schmidt estimate for the singular values of $V_d A$. Since $\rank V_d=d$, it follows that $\norm{V_d}_{\mathcal W_1}\le d$.

For the entropy lower bound, consider the real cube $[-1,1]^d\subset B_{\ell_\infty^d}$. For complex scalars, taking real parts of any centers and restricting the balls to the real cube does not increase the covering radii. The volume of the real Euclidean unit ball satisfies
\[
 \operatorname{vol}(B_2^d)\le(2\pi e/d)^{d/2};
\]
indeed, $\int_{\R^d}e^{-d\norm{x}_2^2/2}\,dx=(2\pi/d)^{d/2}$ and the integrand is at least $e^{-d/2}$ on $B_2^d$. Any covering by $2^{d-1}$ Euclidean balls of radius $\varepsilon$ therefore satisfies
\[
 2^d\le 2^{d-1}\varepsilon^d(2\pi e/d)^{d/2}.
\]
It follows that $e_d(V_d)\ge\sqrt{d/(2\pi e)}$, proving \eqref{eq:Vcomparison}.

Let $\mathcal A_1,\mathcal A_2$ be quasi-Banach operator ideals and suppose finite-rank maps $T_m:X_m\to Y_m$ satisfy $\norm{T_m}_{\mathcal A_1}>0$ and
\[
 \norm{T_m}_{\mathcal A_2}/\norm{T_m}_{\mathcal A_1}\ge2^{2m}.
\]
On $X=(\bigoplus_m X_m)_{c_0}$ and $Y=(\bigoplus_m Y_m)_{c_0}$ let $P_m:X\to X_m$ and $Q_m:Y\to Y_m$ be the coordinate projections, and $I_m:X_m\to X$, $J_m:Y_m\to Y$ the coordinate embeddings. All these maps have norm one. The series
\[
 T=\sum_{m\ge1}\frac{2^{-m}}{\norm{T_m}_{\mathcal A_1}}J_mT_mP_m
\]
converges in $\mathcal A_1(X,Y)$ by the Aoki--Rolewicz theorem. On the other hand, $Q_mTI_m=2^{-m}T_m/\norm{T_m}_{\mathcal A_1}$, so membership in $\mathcal A_2$ would imply $\norm T_{\mathcal A_2}\ge2^m$ for every $m$. Apply the construction to subsequences of $U_d$ and $V_d$, using \eqref{eq:Ucomparison} and \eqref{eq:Vcomparison}, to obtain both noninclusions.

By Lemma~\ref{lem:hilbertideals}, $\mathcal E_1(\ell_2,\ell_2)=\Lop_{d_{1,\infty}}^{\APP}(\ell_2,\ell_2)$. Suppose $\mathcal E_1=\Lop_Z^{\APP}$. For $u\in c_0(\N_0)$ let $D_u$ be the diagonal on $\ell_2$ with entry $o_k(u)$ on $\Delta_k$. Its entries are nonnegative and nonincreasing, so $a_{2^k}(D_u)=o_k(u)$. By \eqref{eq:solid}, $u\in Z$ if and only if $(o_k(u))_{k\ge0}\in Z$. Hence
\[
 u\in Z\quad\Longleftrightarrow\quad D_u\in\mathcal E_1(\ell_2,\ell_2)\quad\Longleftrightarrow\quad \sup_{k\ge0}2^k o_k(u)<\infty.
\]
Thus $Z=d_{1,\infty}$. But $\Lop_{d_{1,\infty}}^{\APP}\subseteq\mathcal W_1$, contradicting the first noninclusion.
\end{proof}

\section{The trace associated with the Argyros--Haydon space}
Let $G$ be an infinite-dimensional Banach space with the scalar-plus-compact property, that is,
\[
 \Lop(G,G)=\K I_G\oplus\mathcal K(G,G).
\]
Define $\varphi:\Lop(G,G)\to\K$ by $\varphi(\alpha I_G+K)=\alpha$.
\begin{lemma}
The map $\varphi$ is a multiplicative linear form of norm one.
\end{lemma}
\begin{proof}
Since compact operators form an ideal, $\varphi$ is linear and multiplicative. If $\alpha\ne0$ and $\norm{\alpha I_G+K}<|\alpha|$, then $\norm{I_G+K/\alpha}<1$, so $-K/\alpha$ is invertible by the Neumann series. This is impossible on an infinite-dimensional space. Thus $|\varphi(\alpha I_G+K)|=|\alpha|\le\norm{\alpha I_G+K}$; equality holds at $I_G$.
\end{proof}

For Banach spaces $X,Y$ and $0<p\le1$, an operator $T\in\Lop(X,Y)$ belongs to $\mathcal N_{(p,G)}(X,Y)$ if it admits an operator-norm convergent representation
\[
 T=\sum_{j=1}^\infty V_jU_j,\qquad U_j\in\Lop(X,G),\quad V_j\in\Lop(G,Y),\qquad
 \sum_{j=1}^\infty(\norm{V_j}\norm{U_j})^p<\infty.
\]
The ideal quasi-norm $\norm T_{\mathcal N_{(p,G)}}$ is the infimum of $(\sum_j(\norm{V_j}\norm{U_j})^p)^{1/p}$ over all such representations. By \cite[Theorem~2.18]{Pietsch2023}, this makes $\mathcal N_{(p,G)}$ a $p$-Banach operator ideal.
For $p=2/3$, Pietsch's construction \cite[Theorem~2.26]{Pietsch2023} gives the formula
\[
 \tau_X^G(T)=\sum_{j=1}^\infty\varphi(U_jV_j),\qquad T\in\mathcal N_{(2/3,G)}(X,X).
\]
Problem~23 of \cite[p.~40]{Pietsch2023} asks for the restriction of this trace to the Hilbert space component when $G=X_K$ is the Argyros--Haydon space.

Write $\mathcal{WC}(X,Y)$ for the weakly compact operators from $X$ to $Y$.
\begin{theorem}[Problem 23]\label{thm:AH}
Let $G$ be a nonreflexive scalar-plus-compact Banach space. The formula for $\tau^G$ defines a bounded singular trace on $\mathcal N_{(2/3,G)}$. For every Banach space $X$,
\begin{equation}\label{eq:AHcompactvanish}
 \tau_X^G(T)=0\qquad(T\in\mathcal N_{(2/3,G)}(X,X)\cap\mathcal{WC}(X,X)).
\end{equation}
In particular, $\tau_X^G=0$ on $\mathcal N_{(2/3,G)}(X,X)$ whenever $X$ is reflexive. For the Argyros--Haydon space $X_K$, the trace in Problem~23 vanishes identically on $\mathcal N_{(2/3,X_K)}(\ell_2,\ell_2)$.
\end{theorem}
\begin{proof}
For a given representation, the scalar series defining $\tau_X^G$ is absolutely convergent, since $|\varphi(U_iV_i)|\le\norm{U_i}\norm{V_i}$ and $\ell_{2/3}\subseteq\ell_1$. Suppose first that $T$ is weakly compact. As in \cite[Lemma~2.25]{Pietsch2023}, let $T=\sum_{i\ge1}V_iU_i$ be a $(2/3,G)$-nuclear representation as in the definition of $\mathcal N_{(2/3,G)}$, with $U_i:X\to G$ and $V_i:G\to X$. Discard zero summands and put $t_i=\norm{U_i}\norm{V_i}$. Replacing $U_i$ by $(t_i^{2/3}/\norm{U_i})U_i$ and $V_i$ by $(t_i^{1/3}/\norm{V_i})V_i$ leaves $V_iU_i$ unchanged and gives
\[
 \norm{U_i}=t_i^{2/3}=\norm{V_i}^2,\qquad
 \sum_i\norm{U_i}=\sum_i\norm{V_i}^2=\sum_i t_i^{2/3}<\infty.
\]
We have
\[
 \sum_{i\ge1}\left(\sum_{j\ge1}\norm{U_iV_j}^2\right)^{1/2}
 \le\left(\sum_{i\ge1}\norm{U_i}\right)\left(\sum_{j\ge1}\norm{V_j}^2\right)^{1/2}<\infty.
\]
Put $A=(\varphi(U_iV_j))_{i,j\ge1}$. Since $|\varphi(B)|\le\norm B$ on $\Lop(G,G)$, the $i$-th row of $A$ defines a functional $a_i\in(\ell_2)^*$ with
\[
 \sum_i\norm{a_i}\le\sum_i\left(\sum_j\norm{U_iV_j}^2\right)^{1/2}<\infty.
\]
Thus the operator $A:\ell_2\to\ell_2$ given by $A=\sum_i a_i\otimes e_i$, where $(a_i\otimes e_i)x=a_i(x)e_i$, is nuclear and its Hilbert space trace is the absolutely convergent sum of its diagonal entries. In particular,
\[
 (A^2)_{ij}=\varphi\left(\sum_{k\ge1}U_iV_kU_kV_j\right)=\varphi(U_iTV_j).
\]
The series inside $\varphi$ converges absolutely in operator norm: its $k$-th term has norm at most $\norm{U_i}\norm{V_j}\norm{V_k}\norm{U_k}$, and the last two factors form a summable sequence of products. The equality follows from continuity and multiplicativity of $\varphi$.\par Since $T$ is weakly compact, so is $U_iTV_j:G\to G$. Every weakly compact $B:G\to G$ has $\varphi(B)=0$: if $B=\alpha I_G+K$ and $\alpha\ne0$, then $I_G=\alpha^{-1}(B-K)$ is weakly compact, contradicting nonreflexivity of $G$. Thus $\varphi(U_iTV_j)=0$ for all $i,j$. Hence $A^2=0$. Since $A(\ell_2)\subseteq\ker A$, both diagonal blocks of $A$ relative to $\ell_2=\ker A\oplus(\ker A)^\perp$ are zero. Taking an orthonormal basis adapted to this decomposition, we obtain
\[
 \tau_X^G(T)=\sum_i\varphi(U_iV_i)=\operatorname{tr}A=0.
\]
Applying this to the difference of two representations of the same operator proves that the scalar sum is independent of the representation. Concatenation also proves additivity, and scaling one factor proves homogeneity. \par If $T\in\mathcal N_{(2/3,G)}(X,Y)$ has representation $T=\sum_i V_iU_i$ and $C\in\Lop(Y,X)$, the representations of $TC$ and $CT$ give in both cases the scalar series $\sum_i\varphi(U_iCV_i)$. This proves the cyclic identity. For each representation,
\[
 |\tau_X^G(T)|\le\sum_i\norm{U_i}\norm{V_i}\le\left(\sum_i(\norm{U_i}\norm{V_i})^{2/3}\right)^{3/2}.
\]
Taking the infimum proves boundedness, and the vanishing on finite-rank operators follows from weak compactness. Every bounded operator on a reflexive Banach space is weakly compact. \par The Argyros--Haydon space has the scalar-plus-compact property and its dual is isomorphic to $\ell_1$ \cite{ArgyrosHaydon2011}; hence it is nonreflexive.
\end{proof}

\section{A trace on an ideal containing all compact operators}
Let $G$ be the real Argyros--Haydon space $X_K$ of \cite{ArgyrosHaydon2011} when $\K=\R$, and its complexification (with the norm \eqref{eq:complexification}) when $\K=\C$. \begin{proposition}
Over either scalar field, $G$ is a nonreflexive $\mathcal L_\infty$-space with the scalar-plus-compact property.
\end{proposition}
\begin{proof}
Over $\R$ these properties follow from \cite{ArgyrosHaydon2011}. For the complex case, a complex-linear endomorphism is of the form $A_\C+iB_\C$, where $A,B$ are bounded real endomorphisms of $X_K$. Writing $A=aI+K_1$ and $B=bI+K_2$ shows that it is a compact perturbation of $(a+ib)I$. Moreover, the real and imaginary parts of any finite family are contained in a real finite-dimensional subspace uniformly isomorphic to a real $\ell_\infty$; complexifying this subspace and the isomorphism preserves its distortion. Nonreflexivity follows because $X_K$ is a complemented real subspace of its complexification.
\end{proof}

Pietsch's construction in \cite{Pietsch2013Strange} and \cite[Theorem~2.26]{Pietsch2023} yields singular traces that are nonzero on an infinite-dimensional identity. Adjoining the compact ideal gives an answer to \cite[Problem~25, p.~42]{Pietsch2023}.

\begin{theorem}[Problem 25]\label{thm:compactsum}
Put $p=2/3$ and define, for Banach spaces $X,Y$,
\begin{align*}
 \mathcal B(X,Y)&=\mathcal N_{(p,G)}(X,Y)+\mathcal K(X,Y),\\
 \norm{T}_{\mathcal B}&=\inf_{T=S+K}\big(\norm S_{\mathcal N_{(p,G)}}^p+\norm K^p\big)^{1/p},
\end{align*}
where $S\in\mathcal N_{(p,G)}(X,Y)$ and $K\in\mathcal K(X,Y)$. Then $\mathcal B$ is a quasi-Banach operator ideal and
\[
 \widetilde\tau_X(S+K)=\tau_X^G(S)\qquad(S\in\mathcal N_{(p,G)}(X,X),\ K\in\mathcal K(X,X))
\]
defines a bounded singular trace on $\mathcal B$ that vanishes on $\mathcal B(X,X)\cap\mathcal{WC}(X,X)$ for every $X$ and satisfies $\widetilde\tau_G(I_G)=1$.

Moreover, $\mathcal B(\ell_2,\ell_2)=\mathcal K(\ell_2,\ell_2)$, and $\mathcal B$ is distinct from every generalized approximation ideal $\A_U^{\APP}$ with $U$ a shift-monotone sequence ideal, every ideal contained in $\{T:x_n(T)\to0\}$, every ideal consisting of operators whose entropy numbers tend to zero, every ideal consisting of operators factoring through Hilbert spaces, and every ideal $\mathcal N_{(s,W)}$ for $0<s\le1$ and an arbitrary Banach space $W$.
\end{theorem}
\subsection*{Proof of Theorem~\ref{thm:compactsum}}
\begin{proof}
By Theorem~\ref{thm:AH}, $\tau_X^G$ vanishes on $\mathcal N_{(p,G)}(X,X)\cap\mathcal K(X,X)$, since compact operators are weakly compact.

If $S_1+K_1=S_2+K_2$, then $S_1-S_2=K_2-K_1$ belongs to $\mathcal N_{(p,G)}(X,X)\cap\mathcal K(X,X)$. Hence $\widetilde\tau$ is well defined. Its linearity and the cyclic identity \eqref{eq:trace} follow from those of $\tau^G$ and the ideal properties of $\mathcal N_{(p,G)}$ and $\mathcal K$. The addition map from the $p$-sum of the two components onto $\mathcal B(X,Y)$ has closed kernel, since both component quasi-norms dominate the operator norm. Thus the quotient $p$-norm is complete.

The ideal inequality follows by applying the ideal inequalities to each decomposition, and the rank-one normalization follows from $\norm T\le\norm T_{\mathcal B}$ and the compact summand. By Theorem~\ref{thm:AH},
\[
 |\widetilde\tau_X(T)|\le\norm S_{\mathcal N_{(p,G)}}\le\big(\norm S_{\mathcal N_{(p,G)}}^p+\norm K^p\big)^{1/p}
 \qquad(T=S+K).
\]
Taking the infimum gives $|\widetilde\tau_X(T)|\le\norm T_{\mathcal B}$. If $T=S+K$ is weakly compact, then so is $S=T-K$, and \eqref{eq:AHcompactvanish} gives $\widetilde\tau_X(T)=\tau_X^G(S)=0$. The one-term representation $I_G=I_G I_G$ gives $\widetilde\tau_G(I_G)=1$.

Every operator in $\A_U^{\APP}$ is approximable in the operator norm, since $U\subseteq c_0$ and $a_n(T)\le a_n(T\mid\A)$. Every operator in a proper entropy ideal as in \cite[Subsection~2.7]{Pietsch2023} is compact. A proper Weyl ideal there cannot contain the identity of any infinite-dimensional Banach space: by Dvoretzky's theorem, for each $n$ there exists a contraction $A_n:\ell_2^n\to G$ bounded below by $1/2$, so $x_n(I_G)\ge1/2$; see \cite{DiestelJarchowTonge1995}. An identity on a nonreflexive space cannot factor through a Hilbert space, which excludes the left-hand extensions. Since $I_G\in\mathcal B(G,G)$ and $G$ is nonreflexive, these observations give the asserted distinctions from those families.

To distinguish $\mathcal B$ from $\mathcal N_{(s,W)}$ ($0<s\le1$), we use the fact that $G$ is an $\mathcal L_\infty$-space \cite{ArgyrosHaydon2011}. There exists $C_G>0$ such that, for each Hilbert space $H$,
\begin{equation}\label{eq:AHsumming}
 \pi_{2,2}(V)\le C_G\norm V\qquad(V\in\Lop(G,H)).
\end{equation}
Indeed, every finite family of vectors of $G$ is contained in a finite-dimensional subspace isomorphic to a finite-dimensional $\ell_\infty$ with uniformly bounded distortion. Apply the little Grothendieck theorem on that subspace (see \cite[Remark~22.4.2]{Pietsch1980}); the weak $\ell_2$ norm of the family is unchanged under the isometric inclusion into $G$, by the Hahn--Banach theorem. Taking the supremum over finite families proves \eqref{eq:AHsumming}.

If $R\in\mathcal N_{(p,G)}(\ell_2,\ell_2)$, take a representation $R=\sum_j V_jU_j$ with $U_j:\ell_2\to G$ and $V_j:G\to\ell_2$. By \eqref{eq:AHsumming},
\[
 \sum_j\pi_{2,2}(V_jU_j)\le C_G\sum_j\norm{V_j}\norm{U_j}<\infty.
\]
Thus $R$ is Hilbert--Schmidt, in particular compact, and $\mathcal B(\ell_2,\ell_2)=\mathcal K(\ell_2,\ell_2)$.

Suppose that $\mathcal B=\mathcal N_{(s,W)}$. Since $I_W$ belongs to $\mathcal N_{(s,W)}(W,W)$, we can write
\[
 I_W=S+K,\qquad S=\sum_{i\ge1}V_iU_i\in\mathcal N_{(p,G)}(W,W),
 \quad K\in\mathcal K(W,W),
\]
with $U_i:W\to G$ and $V_i:G\to W$. The operator $S=I_W-K$ is Fredholm. By openness of the Fredholm set in the operator norm, some finite partial sum $S_m=\sum_{i=1}^mV_iU_i$ is Fredholm. Choose a bounded operator $L:W\to W$ such that $LS_m=I_W-F$ with $F$ of finite rank. Indeed, invert $S_m$ on a complement of its kernel and extend the inverse by zero on a complement of its range. Thus
\begin{equation}\label{eq:AHparametrix}
 I_W=\sum_{i=1}^mLV_iU_i+F.
\end{equation}
Let $H$ be an arbitrary Hilbert space and $B:W\to H$ bounded. By \eqref{eq:AHparametrix},
\[
 B=\sum_{i=1}^m BLV_iU_i+BF.
\]
Applying \eqref{eq:AHsumming} to $BLV_i:G\to H$ and the ideal inequality for $\pi_{2,2}$, we get
\begin{align*}
 \pi_{2,2}(B)&\le \sum_{i=1}^m\pi_{2,2}(BLV_i)\norm{U_i}+\norm B\pi_{2,2}(F)\\
 &\le C_W\norm B,\qquad
 C_W=C_G\sum_{i=1}^m\norm{LV_i}\norm{U_i}+\pi_{2,2}(F)<\infty.
\end{align*}
In particular, this constant is independent of $H$ and $B$.

For $R\in\mathcal N_{(s,W)}(\ell_2,\ell_2)$ take a representation
\[
 R=\sum_{j\ge1}B_jA_j,\qquad A_j:\ell_2\to W,\quad B_j:W\to\ell_2,
 \qquad \sum_{j\ge1}(\norm{B_j}\norm{A_j})^s<\infty.
\]
Since $0<s\le1$, we have $\sum_j\norm{B_j}\norm{A_j}<\infty$. Moreover,
\[
 \sum_{j\ge1}\pi_{2,2}(B_jA_j)\le C_W\sum_{j\ge1}\norm{B_j}\norm{A_j}<\infty.
\]
Completeness of the ideal of absolutely $2$-summing operators shows that $R\in\mathcal P_{2,2}(\ell_2,\ell_2)$, which is the Hilbert--Schmidt class. But the compact operator $D:\ell_2\to\ell_2$, $D e_j=j^{-1/2}e_j$, is not Hilbert--Schmidt and belongs to $\mathcal B(\ell_2,\ell_2)$ by construction. This is a contradiction.
\end{proof}

\section*{Declarations}
\noindent\textbf{Funding.} D. N\'u\~nez-Alarc\'on, D. Pellegrino and D. M. Serrano-Rodr\'iguez are supported by the Conselho Nacional de Desenvolvimento Cient\'ifico e Tecnol\'ogico (CNPq, Brazil) through Grants No.~406457/2023-9 (CNPq/MCTI Call No.~10/2023) and No.~403964/2024-5 (MCTI/CNPq Call No.~16/2024). D. Pellegrino is also supported by CNPq Grant No.~305807/2025-0.

\medskip
\noindent\textbf{Use of generative AI.} ChatGPT (OpenAI) was used in the exploration of the problems, the development of mathematical arguments (including the determinant and Fourier coefficient estimates and the construction of traces from dyadic spectral sums), and the revision of the manuscript.

\medskip
\noindent\textbf{Competing interests.} The authors declare that they have no competing interests.

\medskip
\noindent\textbf{Data availability.} No datasets were generated or analysed in this study.

% Funding applicability, authorship and declarations are to be confirmed by all authors before submission.

\end{document}